\documentclass[11pt]{article}
\usepackage{amsmath, amsthm, amssymb,amscd, amsfonts}

\usepackage{tkz-euclide, float}
\usetikzlibrary{shapes, calc} 
\usetikzlibrary{bbox}
\usetikzlibrary{decorations.markings, calligraphy, decorations.pathmorphing}

\tikzset{
hybrid edge/.style={
    draw=black, solid, shorten <= 6pt, shorten >= 6pt,
    preaction={draw=black, dotted}
  }
}

\usepackage{enumerate, enumitem, bm}

\usepackage{fullpage, verbatim, subcaption, array, tabularx, comment}
\usepackage{tikz, xcolor, graphicx}
\tikzstyle{uStyle}=[shape = circle, minimum size = 2pt, inner sep =2.5pt, outer sep = 0pt, draw, fill=white]
\tikzstyle{myStyle}=[shape = circle, draw, fill=black, scale=0.5]

\definecolor{mypurple}{RGB}{208,134,255}
\definecolor{myblue}{RGB}{10,120,253}
\definecolor{myred}{RGB}{205,7,7}
\definecolor{mygreen}{RGB}{0,153,0}
\definecolor{myorange}{RGB}{244,154,33}
\definecolor{myyellow}{RGB}{225,225,2}
\definecolor{mydarkpurple}{RGB}{127,0,225}

\usepackage{url,hyperref}
\hypersetup{colorlinks=true,linkcolor=black,anchorcolor=blue,citecolor=black,filecolor=blue,urlcolor=blue,bookmarksnumbered=true,pdfview=FitB}

\usepackage{thmtools}
\usepackage{thm-restate}
\usepackage{soul}
\usepackage{cleveref}
\usepackage[all,arc]{xy}
\usepackage{mathrsfs}
\usepackage{mathtools}

\usepackage{todonotes}

\RequirePackage{marginnote,hyperref}
\newtheorem{lem}{Lemma}
\newtheorem*{plem}{Main $P_5$ Lemma}
\newtheorem*{ylem}{Main $Y$ Lemma}

\newtheorem{conj}{Conjecture}
\newtheorem{thm}{Theorem}
\newtheorem{obs}[lem]{Observation}

\newtheorem{claim}{Claim}

\newtheorem*{key-lem}{Key Lemma}

\theoremstyle{definition}
\newtheorem{definition}{Definition}[section]

\newcommand{\tos}{\rightsquigarrow}
\newcommand{\from}{\leftarrow}

\providecommand{\keywords}[1]
{
  \small	
  \textbf{\textit{Keywords---}} #1
}

\title{Dichromatic bounds for triangle-free digraphs forbidding orientations of 5-vertex trees}
\author{Reem Mahmoud\thanks{Computer Science Program, New York University Abu Dhabi, Abu Dhabi, UAE; \texttt{rm7230@nyu.edu}}\and Arpi Prazyan\thanks{Computer Science Program, New York University Abu Dhabi, Abu Dhabi, UAE; \texttt{ap9419@nyu.edu}} \and 
Syed Mahmudul Kabir Ratul\thanks{Computer Science Program, New York University Abu Dhabi, Abu Dhabi, UAE; \texttt{sr6845@nyu.edu}}}

\date{\today}

\newcommand{\dchi}{\overset{\rightarrow}{\chi}}
\newcommand{\lchi}{\overset{\rightarrow}{\chi_l}}

\begin{document}

\maketitle

\begin{abstract}
We continue a line of work on the Aboulker--Charbit--Naserasr conjecture, which asserts that for every oriented forest $F$, the class of $F$-free oriented graphs has bounded dichromatic number. We consider the case when $F$ is a 5-vertex tree. Let $Y$ be the graph obtained by subdividing one edge of the claw. We prove that every triangle-free oriented graph with no induced copy of a fixed orientation of $P_5$, other than the antidirected $P_5$, or a mixed orientation of $Y$ has dichromatic number at most 23. For the remaining orientations, we establish the same bound under additional restrictions forbidding certain induced oriented cycles of length four or five. Our proofs build on the dipolar-set method used in the literature and introduce the notion of a semi-dipolar set, which relaxes the conditions of a dipolar set by allowing a bounded number of vertices with restricted external neighborhoods, together with a bounded exceptional set. 
\end{abstract}


\section{Introduction}

A central problem in graph coloring is to understand when we can bound the chromatic number of a graph in terms of its clique number. In particular, given a class of graphs $\mathcal{G}$ where $\omega(G)$ is bounded for every $G\in\mathcal{G}$ but $\chi(G)$ is arbitrarily large in comparison, what can be deduced about the structure of $G$? Does $G$ necessarily contain a copy of a particular subgraph $H$? Equivalently, is forbidding $H$ as an induced subgraph of $G$ sufficient to bound $\chi(G)$ in terms of $\omega(G)$? This line of research has been widely studied within the framework of \emph{$\chi$-boundedness}. A class of graphs $\mathcal{G}$ is \emph{$\chi$-bounded} if there is a function $f$ such that every $G\in\mathcal{G}$ satisfies $\chi(G)\leq f(\omega(G))$. Given some graph $H$, the class $\mathcal{G}$ \emph{forbids $H$}, or is \emph{$H$-free}, if $G$ does not contain $H$ as an induced subgraph for every $G\in\mathcal{G}$. Similarly, we also define \emph{$H$-free} for a graph $G$. Thus, the goal is to determine for which graphs $H$ every $H$-free class of graphs is $\chi$-bounded. Such graphs $H$ are called \emph{$\chi$-bounding}. Since all such classes are defined in terms of forbidding subgraphs, all classes are \emph{hereditary}, i.e., they are closed under taking induced subgraphs. 

Given a class of graphs $\mathcal{G}$, observe that when the clique number is bounded, $\mathcal{G}$ implicitly forbids a clique. Indeed, given some fixed $k$, if $\omega(G)\le k$ for every $G\in\mathcal{G}$, then $\mathcal{G}$ is $K_{k+1}$-free. However, cliques are not $\chi$-bounding. For instance, $K_3$ is not $\chi$-bounding. This is witnessed by multiple constructions of triangle-free graph classes in the literature with unbounded chromatic number. One prime example is the Mycielski\footnote{The Mycielski class of graphs is a sequence of graphs $\{M_k\}_{k=2}^{\infty}$ such that $M_2=K_2$ and, for every $k\ge3$, each $M_k$ is formed inductively as follows: Start with a copy of $M_{k-1}$, say $V(M_{k-1})=\{v_1,\dots,v_n\}$. Add an independent set of vertices $U=\{u_1,\dots,u_n\}$. For every $v_iv_j\in E(M_{k-1})$, add the edges $v_iu_j$ and $v_ju_i$ in $M_k$. Finally, add an apex vertex $u$ adjacent to all vertices of $U$. The Mycielski graphs are triangle-free and satisfy $\chi(M_k)=k$.} class \cite{mycielski} whose graphs $G$ are triangle-free, i.e., $\omega(G)\le2$, but $\chi(G)$ can be arbitrarily large. In fact, Erd\H{o}s \cite{erdos} showed that for every $g,k\ge1$, there exists a (random) graph $G$ with girth greater than $g$ and $\chi(G)>k$. Consequently, when $H$ contains a cycle, there exists an $H$-free class, namely the class of graphs with girth greater than the length of the cycle in $H$, which is not $\chi$-bounded. Therefore, for $H$ to be $\chi$-bounding, $H$ must necessarily be a forest. The Gy\'arf\'as--Sumner conjecture, proposed independently by Gy\'arf\'as and Sumner, asserts that this necessary condition is also sufficient. 

\begin{conj}[\cite{gyarfas,sumner}]
For every forest $F$, the class of $F$-free graphs is $\chi$-bounded, i.e., $F$ is $\chi$-bounding.
\label{GS-conj}
\end{conj} 

It is not too hard to show that the conjecture can be restricted to trees instead of forests\footnote{One can show that a forest is $\chi$-bounding if and only if every one of its components is $\chi$-bounding.}. Thus far, the conjecture has been proved for special trees, such as paths, brooms, and stars, \cite{gyarfas,gyarfas2}, and then, more generally, for subdivisions of stars \cite{star-subdivision}, trees of radius two \cite{radius2trees,radius2trees2}, and for some other cases \cite{radius,radius2}. Nevertheless, the conjecture remains open in general; see Scott and Seymour \cite{survey} for a survey.  

There is a natural directed analogue of this question. It relates to the notion, introduced by Neumann-Lara \cite{neumannlara}, of the \emph{dichromatic number} of a digraph. Denote by $[k]$ the set $\{1,\dots,k\}$. A digraph $D$ is \emph{acyclic} if it contains no directed cycles. A \emph{$k$-dicoloring} of $D$ is a mapping $\phi:V(D)\to [k]$ such that $D[\phi^{-1}(i)]$ is acyclic for every $i\in[k]$, i.e., every color class induces an acyclic subdigraph in $D$. If a $k$-dicoloring of $D$ exists, then $D$ is \emph{$k$-dicolorable}. The \emph{dichromatic number} of $D$, denoted $\dchi(D)$, is the smallest integer $k$ such that $D$ is $k$-dicolorable. Note that $\dchi(D)\le\chi(D)$ where $\chi(D)$ is the chromatic number of the underlying undirected graph. For a class of digraphs $\mathcal{D}$, let $\dchi(\mathcal{D})=\max_{D\in \mathcal{D}}\dchi(D)$ (if no maximum exists, $\dchi(\mathcal{D})=\infty$). 

We write $\omega(D)$ for the clique number of the underlying undirected graph. 
A class of digraphs $\mathcal{D}$ is \emph{$\dchi$-bounded} if there is a function $f$ such that $\dchi(D)\leq f(\omega(D))$ for every $D\in\mathcal{D}$. We say $\mathcal{D}$ \emph{forbids $H$} (equivalently, $\mathcal{D}$ is \emph{$H$-free}) for some digraph (resp. graph) $H$ if $D$ (resp. the underlying graph of $D$) does not contain $H$ as an induced subdigraph (resp. subgraph). If $\mathcal{D}$ forbids a set of graphs $\mathcal{H}=\{H_1,\dots,H_k\}$, we say $\mathcal{D}$ is \emph{$\mathcal{H}$-free} or $(H_1,\dots,H_k)$-free. We define the notion of freeness similarly for a digraph $D$. A digraph $H$ (resp. set of digraphs $\mathcal{H}$) is \emph{$\dchi$-bounding} if every $H$-free (resp. $\mathcal{H}$-free) class of digraphs is $\dchi$-bounded. Aboulker, Charbit, and Naserasr proposed the following directed parallel of Conjecture~\ref{GS-conj}, which will be the guiding problem in this paper.

\begin{conj}[\cite{ACNconj}]
For every oriented forest $F$, the class of $F$-free oriented graphs is $\dchi$-bounded, i.e., $F$ is $\dchi$-bounding.
\label{conj-ACN}
\end{conj}

Similar to the undirected case, a $\dchi$-bounding digraph $H$ must be a forest. In fact, if $\mathcal{H}=\{H_1,H_2,\dots,H_k\}$ is $\dchi$-bounding, then some $H_i\in \mathcal{H}$ is a forest. This is due to constructions of Harutyunyan and Mohar \cite{HarutyunyanMohar} of triangle-free oriented graphs with unbounded girth and dichromatic number. This also means $H$ must be an oriented graph, i.e., it cannot contain digons. Once again, the conjecture can be constrained to oriented trees. The restriction to oriented graphs is also essential. If digons are allowed, the bidirected versions of triangle-free graphs with arbitrarily large chromatic number give immediate obstructions.
Thus, throughout the paper, we assume all digraphs are oriented graphs.

Only a few cases of Conjecture~\ref{conj-ACN} are known. It holds when $F$ is an oriented star, by a result of Chudnovsky, Scott and Seymour~\cite{oriented-star}\footnote{In fact, they showed that every orientation of a star is $\chi$-bounding, which is stronger.}. 
In the same paper, the authors also showed that the conjecture holds for two of the four orientations of $P_4$. Cook, Masa\v{r}\'ik, Pilipczuk, Reinald and Souza~\cite{p4} subsequently handled the remaining two orientations. 

A complementary line of work concerns triangle-free digraphs. Aboulker, Aubian, Charbit, and Thomass\'e~\cite{p6} proved that every triangle-free digraph with no induced directed $P_6$ has bounded dichromatic number; their argument gave the bound $382$. Chen and Hou~\cite{p7} later improved this bound to $178$. They also showed that triangle-free digraphs with no induced directed $P_7$ and no induced directed $C_4$ have dichromatic number at most $190$. 

Since every tree on at most four vertices is a star or $P_4$, the results in \cite{oriented-star, p4} settle the conjecture for all oriented trees on at most four vertices. Trees on five vertices are the natural next step. The possible structures with five vertices include: $P_5$, $K_{1,4}$, and the $Y$-tree obtained from $K_{1,3}$ by subdividing one edge. The $K_{1,4}$ graph is already covered by~\cite{oriented-star}. In this paper we prove the triangle-free case of Conjecture~\ref{conj-ACN} for most orientations of $P_5$ and $Y$, and for the remaining ones under an additional assumption. To state the result, we call the orientation of $P_5$ in which every vertex is a source or a sink the \emph{antidirected} $P_5$, and we call an orientation of $Y$ \emph{mixed} if one of the two leaves adjacent to the vertex of degree three is an in-neighbor and the other is an out-neighbor of that vertex; see Figures~\ref{path-figs} and~\ref{y-figs}.

\begin{thm}
\label{thm:main}
Let $H$ be an orientation of $P_5$ or of $Y$, and let $D$ be a $(K_3,H)$-free digraph.
\begin{enumerate}[label=\textup{(\alph*)}]
\item If $H$ is an orientation of $P_5$ other than the antidirected $P_5$, or a mixed orientation of $Y$, then $\dchi(D)\le 23$.
\item If $H$ is the antidirected $P_5$ or an orientation of $Y$ that is not mixed, then $\dchi(D)\le 23$, provided that $D$ also has no induced copy of one or two particular oriented cycles of length four or five, which depend on $H$ and are specified in Section~2.
\end{enumerate}
\end{thm} 

For several orientations the bounds we obtain are much smaller than $23$. We do not attempt to optimize the bounds. Together with the results on stars and on $P_4$, Theorem~\ref{thm:main} settles the triangle-free case of Conjecture~\ref{conj-ACN} for every oriented tree on at most five vertices, except the antidirected path and the orientations of $Y$ that are not mixed, for which we need the assumption in~(b). We suspect this assumption can be removed.

\begin{conj}
\label{our-conj}
For every oriented forest $F$ on five vertices, the class of $(K_3,F)$-free digraphs is $\dchi$-bounded. 
\end{conj}

Note that when $H$ is a directed $P_5$, the result follows from~\cite{p6} (with bound $178$ by~\cite{p7}) since a directed $P_5$ is an induced subdigraph of a directed $P_6$. Nevertheless, we independently prove the case when $H$ is a directed $P_5$ for completeness, ultimately providing a tighter bound.

Studying the restricted triangle-free case of Conjecture~\ref{conj-ACN} directly tests whether the obstruction to bounded dichromatic number comes from dense tournament interactions or purely from sparse, triangle-free cycle structures. Theorem~\ref{thm:main} also partially answers a question of Cook, Masa\v{r}\'ik, Pilipczuk, Reinald and Souza in~\cite{p4}. The authors ask whether there exist an integer $t\ge5$ and an orientation $H$ of $P_t$ such that the class of $(K_3,H)$-free digraphs has unbounded dichromatic number? Our results show that if $t$ exists, then either $t\ge6$ or $H$ is the antidirected $P_5$. In light of Conjecture~\ref{our-conj}, we believe it is the former.

The paper is organized as follows. Section~2 contains definitions and auxiliary lemmas, Section~3 deals with orientations of $P_5$, and Section~4 with orientations of $Y$.




\section{Proof Outline and Preliminaries}\label{sec1}

Given a digraph $D$, vertices $u,v\in V(D)$ and $S\subseteq V(D)$, we denote by $D[S]$ the subdigraph of $D$ induced by the vertices of $S$. Let $D-S$ be the digraph $D[V(D)-S]$. We write $u\to v$ to denote an arc from $u$ to $v$ in $D$, and $u\not\to v$ to mean no such arc exists. We use $uv$ or $vu$ interchangeably to denote an edge between $u$ and $v$ in the underlying graph of $D$. Let $N^+_S(v)=\{w\in S: v\to w\}$ and $N^-_S(v)=\{w\in S: w\to v\}$ (when $S=D$ we drop the subscript). We say the vertices in $N^+(v)$ and $N^-(v)$ are the \emph{out-neighbors} and \emph{in-neighbors} of $v$, respectively. 
Note that $N_S(v)=N_S^+(v)\cup N_S^-(v)$. Let $N^+(S)=\cup_{x\in S}N^+(x)$ and $N^+[S]=S\cup (\cup_{x\in S}N^+(x))$. Define $N^-(S)$, $N^-[S]$, $N(S)$, and $N[S]$ analogously. A directed path from $u$ to $v$ is denoted $u\rightsquigarrow v$. The length $\ell(P)$ of a path $P$ is the number of edges of $P$. 
A path is \emph{even} (resp. \emph{odd}) if its length is even (resp. odd). 

A \emph{list-assignment} of $D$ is a function $L$ that assigns each vertex $v\in V(D)$ a list $L(v)$ of colors. If $|L(v)|=k$ for every $v\in V(D)$, then $L$ is a $k$-assignment. Given a $k$-assignment $L$ of $D$, a \emph{$k$-list-dicoloring} $\phi$ of $D$ is a $k$-dicoloring of $D$ such that $\phi(v)\in L(v)$ for every $v\in V(D)$. If a $k$-list-dicoloring of $D$ exists, then $D$ is \emph{$k$-list-dicolorable}. We say $D$ is \emph{$k$-dichoosable} if it is $k$-list-dicolorable for every $k$-assignment $L$. The \emph{dichoice number} of $D$, denoted $\lchi$, is the smallest integer $k$ such that $D$ is $k$-dichoosable. Observe that a $k$-dichoosable digraph is $k$-dicolorable, but the converse is not necessarily true.

\medskip
To prove our results, we pick a digraph $D$ from the intended class of digraphs. 
Our proofs rely on the existence of a special set of vertices in $D$. We say $S\subseteq V(D)$ is a \emph{dipolar} set of $D$ if $S$ can be partitioned into sets $S^+$ and $S^-$, where $S^+$ (resp. $S^-$) satisfies $N^+(x)\subseteq S$ (resp. $N^-(x)\subseteq S$) for each $x\in S^+$ (resp. $x\in S^-$). We call $S^+$ and $S^-$ \emph{parts} of $S$. It is possible that $S^+$ or $S^-$ is empty, but not both; in particular, $S\neq\emptyset$. Dipolar sets were first introduced in \cite{ACNconj} as ``nice sets" and later renamed in \cite{p4}. Given a class of digraphs $\mathcal{D}$, the authors in \cite{ACNconj} showed that if every $D\in\mathcal{D}$ contains a dipolar set with bounded dichromatic number, then $\dchi(\mathcal{D})$ is also bounded. 

\begin{lem}[\cite{ACNconj}]
\label{dipolar-lem}
Let $\mathcal{D}$ be a hereditary class of digraphs. If there exist $c_1,c_2\ge0$ such that each $D\in \mathcal{D}$ contains a dipolar set $S$ (with parts $S^+$ and $S^-$ as defined above) satisfying $\dchi(S^+)\leq c_1$ and $\dchi(S^-)\leq c_2$, then $\dchi(\mathcal{D})\leq c_1+c_2$.
\end{lem}


Therefore, our goal is to find a dipolar set $S$ in $D$ with bounded dichromatic number. Using a similar approach to that used in \cite{p6}, we construct $S$ from a structured subdigraph $C$ of $D$, its neighborhood, along with selected second-neighborhoods. Usually, $C$ is a shortest odd directed cycle, or a copy of a small oriented cycle when the digraph contains one. The forbidden orientations of $P_5$ often force this set to be dipolar directly. For certain orientations of $Y$, however, some vertices cannot be made fully safe. 
So, we introduce \emph{semi-dipolar sets}, which relax the dipolarity conditions: such sets may contain vertices with a bounded number of out-neighbors outside $S$, vertices with a bounded number of in-neighbors outside $S$, and a bounded number of vertices with no restriction at all. Using list dicolorings, we show that semi-dipolar sets still bound the dichromatic number. 

\medskip
Given $S\subseteq V(D)$, $S'\subseteq S$, and $k\ge0$, we say $S'$ is \emph{$k$-out-safe} in $S$ if, for each $x\in S'$, at most $k$ out-neighbors of $x$ are not in $S$. Similarly, we say $S'$ is \emph{$k$-in-safe} in $S$ if, for each $x\in S'$, at most $k$ in-neighbors of $x$ are not in $S$. 
We say $S\subseteq V(D)$ is a \emph{semi-dipolar} set of $D$ if $S$ can be partitioned into sets $S^+$, $S^-$, $S_b^+$, $S_b^-$, and $S_b$, where (i) $S^+$ and $S^-$ are 0-out-safe and 0-in-safe in $S$, respectively, and (ii) $S_b^+$ and $S_b^-$ are $k_1$-out-safe and $k_2$-in-safe in $S$, respectively, for some $k_1,k_2\ge1$
The set $S_b$ is unrestricted, i.e., it may be out-safe, or in-safe, or neither. We say $S_b$ is \emph{bad} in $S$. We call $S^+$, $S^-$, $S_b^+$, $S_b^-$, and $S_b$ \emph{parts} of $S$. Some parts of $S$ may be empty, but not all; in particular, one of $S^+$ and $S^-$ is not empty. Observe that $S$ is a dipolar set of $D$ if and only if $S_b^+=S_b^-=S_b=\emptyset$. The following lemma is a generalization of Lemma~\ref{dipolar-lem} to semi-dipolar sets and will be key in proving our results particularly for $Y$-free digraphs.

\begin{lem}
\label{semi-dipolar-lem}
Let $\mathcal{D}$ be a hereditary class of digraphs. If there exist \begin{itemize}
\item $c_1,c_2,c_3\ge0$,
\item $c_1^+,c_2^+,\dots,c^+_p\ge0$, and
\item $c_1^-,c_2^-,\dots,c^-_q\ge0$ 
\end{itemize}

such that each $D\in\mathcal{D}$ contains a semi-dipolar set $S$ satisfying:
\begin{itemize}
    \item[(i)] $S$ has parts $S^+$, $S^-$, $S_b^+$, $S_b^-$, and $S_b$ as defined above for some $k_1,k_2\in\mathbb{Z}^+$,
    \item[(ii)] $S^+_b$ and $S^-_b$ can be partitioned into subsets $S^+_1,S^+_2\dots,S^+_p$ and $S^-_1,S^-_2\dots,S^-_q$, respectively,
    \item[(iii)] $\dchi(S^+)\le c_1$ and $\dchi(S^-)\le c_2$,
    \item[(iv)] $|S_b|\le c_3$,
    \item[(v)] $\lchi(S^+_i)\le c^+_i-k_1$ and $\lchi(S^-_j)\le c^-_j-k_2$ for each $i\in[p]$ and $j\in[q]$, where $c^+_i-k_1$ and $c^-_j-k_2$ are nonnegative,
\end{itemize}

then $\dchi(\mathcal{D})\le c_1+c_2+c_3+\sum_{i=1}^pc^+_i+\sum_{i=1}^qc^-_i$.
\end{lem}

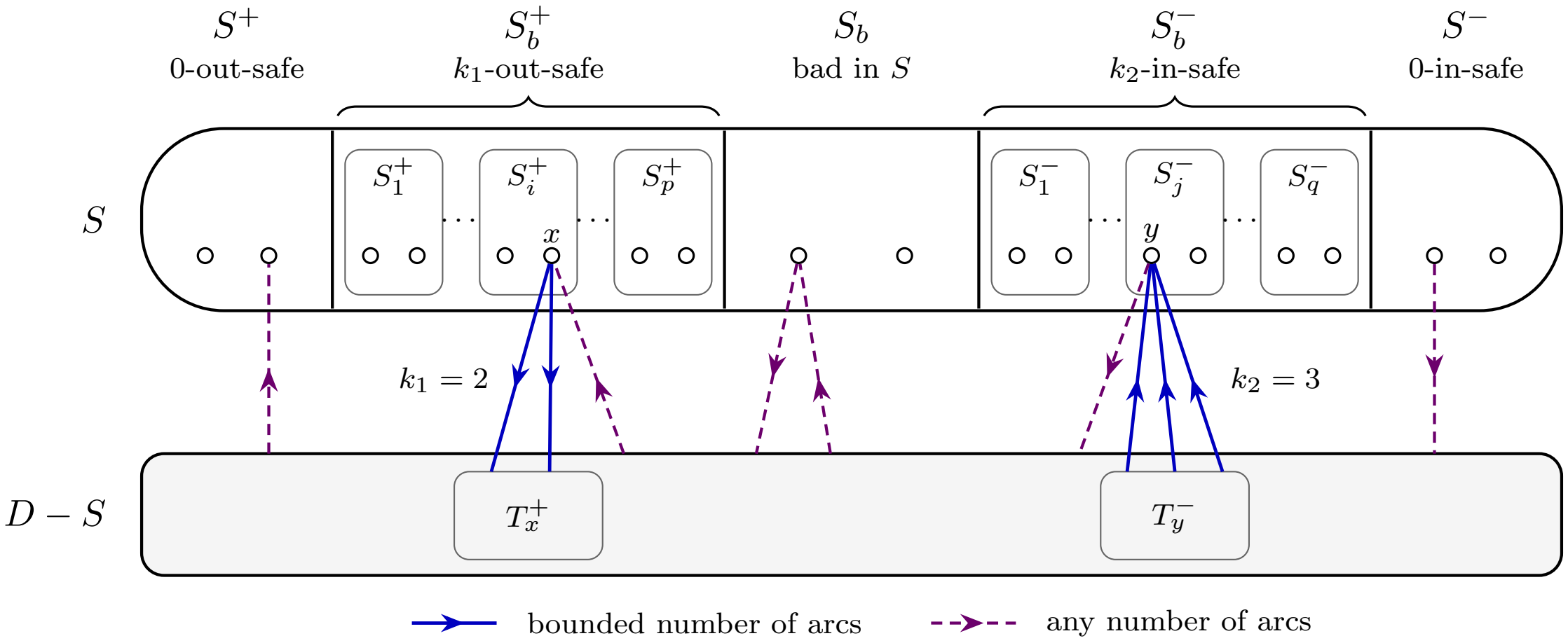
\begin{figure}[!h]
\centering
\begin{tikzpicture}[
  font=\small,
  vtx/.style={circle, draw, fill=white, inner sep=1.4pt, line width=0.6pt},
  mid/.style={postaction={decorate},
    decoration={markings, mark=at position #1 with {\arrow{Stealth[length=2.2mm,width=1.7mm]}}}},
  bnd/.style={draw=blue!75!black, line width=0.9pt, mid=#1},
  bnd/.default=0.55,
  free/.style={draw=violet!85!black, line width=0.8pt, dash pattern=on 3pt off 2pt, mid=#1},
  free/.default=0.55,
  brc/.style={decorate, decoration={brace, amplitude=5pt}, line width=0.6pt},
]

\draw[thick, rounded corners=22pt] (-6.7,-1.1) rectangle (6.7,0.62);
\foreach \x in {-4.9,-1.2,1.2,4.9}{
  \draw[thick] (\x,-1.08) -- (\x,0.60);
}

\draw[brc] (-4.85,0.74) -- (-1.25,0.74);
\draw[brc] ( 1.25,0.74) -- ( 4.85,0.74);
\node[anchor=base] at (-5.8,1.48) {$S^{+}$};
\node[anchor=base] at (-3.05,1.48) {$S^{+}_{b}$};
\node[anchor=base] at ( 0   ,1.48) {$S_{b}$};
\node[anchor=base] at ( 3.05,1.48) {$S^{-}_{b}$};
\node[anchor=base] at ( 5.8,1.48) {$S^{-}$};

\node[anchor=east] at (-6.9,-0.24) {$S$};

\node[anchor=base] at (-5.8,1.10) {\scriptsize $0$-out-safe};
\node[anchor=base] at (-3.05,1.10) {\scriptsize $k_1$-out-safe};
\node[anchor=base] at ( 0   ,1.10) {\scriptsize bad in $S$};
\node[anchor=base] at ( 3.05,1.10) {\scriptsize $k_2$-in-safe};
\node[anchor=base] at ( 5.8,1.10) {\scriptsize $0$-in-safe};

\begin{scope}[gray!80!black, line width=0.4pt, rounded corners=4pt]
  \foreach \a in {-4.78,-3.51,-2.24, 1.32,2.59,3.86}{
    \draw (\a,-0.95) rectangle ++(0.92,1.37);
  }
\end{scope}
\node at (-4.32,0.17) {\scriptsize $S^{+}_{1}$};
\node at (-3.05,0.17) {\scriptsize $S^{+}_{i}$};
\node at (-1.78,0.17) {\scriptsize $S^{+}_{p}$};
\node at ( 1.78,0.17) {\scriptsize $S^{-}_{1}$};
\node at ( 3.05,0.17) {\scriptsize $S^{-}_{j}$};
\node at ( 4.32,0.17) {\scriptsize $S^{-}_{q}$};
\foreach \x in {-3.685,-2.415,2.415,3.685}{
  \node at (\x,-0.25) {\scriptsize $\cdots$};
}

\foreach \x/\n in {-6.1/a1,-5.5/a2,
                   -4.54/p1,-4.10/p2,
                   -3.27/p3,-2.83/x,
                   -2.00/p5,-1.56/p6,
                   -0.5/b1,0.5/b2,
                    1.56/q1,2.00/q2,
                    2.83/y,3.27/q4,
                    4.10/q5,4.54/q6,
                    5.5/c1,6.1/c2}{
  \node[vtx] (\n) at (\x,-0.58) {};
}
\node[font=\scriptsize, anchor=south, inner sep=1pt] at (x.north) {$x$};
\node[font=\scriptsize, anchor=south, inner sep=1pt] at (y.north) {$y$};

\draw[thick, rounded corners=6pt, fill=gray!8] (-6.7,-3.6) rectangle (6.7,-2.45);
\begin{scope}[gray!80!black, line width=0.4pt, rounded corners=4pt]
  \draw (-3.75,-3.45) rectangle (-2.35,-2.62);
  \draw ( 2.35,-3.45) rectangle ( 3.75,-2.62);
\end{scope}
\node at (-3.05,-3.03) {\scriptsize $T^{+}_{x}$};
\node at ( 3.05,-3.03) {\scriptsize $T^{-}_{y}$};

\node[anchor=east] at (-6.9,-3.025) {$D-S$};

\draw[free=0.45] (-5.5,-2.45) -- (a2);

\draw[bnd=0.6]  (x) -- (-3.4,-2.62);
\draw[bnd=0.6]  (x) -- (-2.85,-2.62);
\draw[free=0.4] (-2.15,-2.45) -- (x);
\node at (-3.85,-1.75) {\scriptsize $k_1=2$};

\draw[free=0.6] (b1) -- (-0.9,-2.45);
\draw[free=0.4] (-0.2,-2.45) -- (b1);

\draw[bnd=0.45] (2.6 ,-2.62) -- (y);
\draw[bnd=0.45] (3.05,-2.62) -- (y);
\draw[bnd=0.45] (3.5 ,-2.62) -- (y);
\draw[free=0.6] (y) -- (2.15,-2.45);
\node at (4.0,-1.75) {\scriptsize $k_2=3$};

\draw[free=0.6] (c1) -- (5.5,-2.45);

\draw[bnd=0.62]  (-4.15,-4.05) -- (-3.35,-4.05);
\node[anchor=west] at (-3.2,-4.05) {\scriptsize bounded number of arcs};
\draw[free=0.62] ( 0.75,-4.05) -- ( 1.55,-4.05);
\node[anchor=west] at ( 1.7,-4.05) {\scriptsize any number of arcs};

\end{tikzpicture}

\captionsetup{font=small, width=0.82\textwidth}
\caption{
An example of a semi-dipolar set $S$ of a digraph $D$ as described in Lemma~\ref{semi-dipolar-lem}. Relevant arcs between $S$ and $D-S$ are shown.}
\label{fig:semidipolar}
\end{figure}

\begin{proof}
Let $c=c_1+c_2+c_3+\sum_{i=1}^pc^+_i+\sum_{i=1}^qc^-_i$ and $Z$ be a set of $c$ colors. Partition $Z$ into sets $Z_1,Z_2,Z_3,Z^+_1\dots,Z^+_p,Z^-_1,\dots,Z^-_q$ such that $|Z_i|=c_i$, $|Z^+_j|=c^+_j$, and $|Z^-_k|=c^-_k$ for every $i\in[3]$, $j\in[p]$, and $k\in[q]$. Suppose $D\in\mathcal{D}$ is a minimum counterexample, i.e., $\dchi(D)\ge c+1$. By assumption, $D$ contains a semi-dipolar set $S$ with parts as defined previously; see Figure~\ref{fig:semidipolar}. Let $H=D-(S-S_b)$. By minimality of $D$, there exists a $c$-dicoloring $\phi$ of $H$. Observe that $|\phi(S_b)|\le c_3$ since $|S_b|\le c_3$. By permuting color classes, we may assume $\phi(S_b)\subseteq Z_3$. 

We will show that we can extend the dicoloring of $H$ to $D$. By (iii), we can dicolor $S^+$ and $S^-$ using $Z_1$ and $Z_2$, respectively. For every $x\in S_b^+$ (resp. $x\in S_b^-$), let $T^+_x$ (resp. $T^-_x$) be the set of out-neighbors (resp. in-neighbors) of $x$ outside $S$; see Figure~\ref{fig:semidipolar}. For each $i\in[p]$ and $j\in[q]$, let $L^+_i$ and $L^-_j$ be the list-assignments of $S^+_i$ and $S^-_j$, respectively, defined as follows: $L^+_i(x)=Z^+_i-\phi(T^+_x)$ and $L^-_j(y)=Z^-_j-\phi(T^-_y)$ for every $x\in S_i^+$ and $y\in S^-_j$. Since $|\phi(T^+_x)|\le |T_x^+|\le k_1$ and $|Z^+_i|=c^+_i$, we have $|L^+_i(x)|\ge c^+_i-k_1$ for each $i\in[p]$, i.e. $L^+_i$ is at least a $(c^+_i-k_1)$-assignment. Similarly, $L^-_j$ is at least a $(c^-_j-k_2)$-assignment for each $j\in[q]$. By (v), we can dicolor $S_i^+$ from $L^+_i$ and $S_j^-$ from $L^-_j$, for each $i\in[p]$ and $j\in[q]$. 

It remains to show that the resulting extended coloring contains no monochromatic directed cycles. We call each $S_i^+$ and $S^-_i$ a \emph{subpart} of $S$. Note that the digraph induced by each part/subpart of $S$ is acyclic, by construction. Furthermore, any directed cycle that crosses between different parts/subparts of $S$ is not monochromatic since we color each part/subpart with a different set of colors. This leaves directed cycles that cross between $D-S$ and a single part/subpart of $S$. Observe that no such cycle exists between $D-S$ and $S^+$ since $S^+$ has no out-neighbors outside $S$. Similarly, no such cycle exists between $D-S$ and $S^-$ since $S^-$ is 0-in-safe. Moreover, any cycles crossing between $D-S$ and $S_b$ are not monochromatic, by the definition of $\phi$. Now let $C$ be a directed cycle that crosses between $D-S$ and $S_i^+$ for some $i\in[p]$. Denote by $x\to y$ an arc of $C$ with $x\in S_i^+$ and $y\in D-S$. By the definition of $L^+_i$, the color on $x$ is different from that on $y$. So, $C$ is not monochromatic. A similar argument works to show that no monochromatic directed cycle crosses between $D-S$ and $S_j^-$ for each $j\in[q]$. Thus, the resulting extended coloring is a $c$-dicoloring of $D$, a contradiction since $\dchi(D)\ge c+1$.  
\end{proof}

Note that both Lemmas~\ref{dipolar-lem} and~\ref{semi-dipolar-lem} require that in-safe sets and out-safe sets are colored differently. So, we may often show that a set $W$ is $k$-dicolorable for some $k\in\mathbb{N}$, but still partition $W$ into its sets of in-safe and out-safe vertices and $k$-dicolor each separately. 

The following lemma provides the initial structured subdigraph from which we will form our (semi-)dipolar sets.

\begin{lem}[\cite{p6}]
\label{odd-cycle-lem}
Every digraph $D$ with no odd directed cycle has $\dchi(D)\leq2$.
\end{lem}

The following two structural lemmas will help bound the dichromatic number of some parts of our (semi-)dipolar sets. The first is a result independently rediscovered by multiple authors. Given a digraph $D$ and an ordering $\sigma$ of $V(D)$, an arc $yx$ is \emph{backward} if $x$ comes before $y$ in $\sigma$. 

\begin{lem}[\cite{gallai,roy,vitaver}]
\label{backward-path-lem}
Let $D$ be a digraph. There exists an ordering $\sigma$ of $V(D)$ with no backward directed path of length $k$ if and only if $\dchi(D)\leq k$.
\end{lem} 

\begin{lem}
\label{p4-lem}
Let $D$ be a $K_3$-free digraph and $C$ be an odd directed cycle in $D$. If $a\in N^-(C)\setminus N^+[C]$ (resp. $a\in N^+(C)\setminus N^-[C]$), then there exist consecutive vertices $w,v,u$ and $z,y,x$ on $V(C)$ such that $\{w,v,u,a\}$ forms an induced directed $P_4$ and $\{x,y,z,a\}$ forms the induced oriented path $z\to y\to x\from a$ (resp. $a\from x\to y\to z$). 
\end{lem}

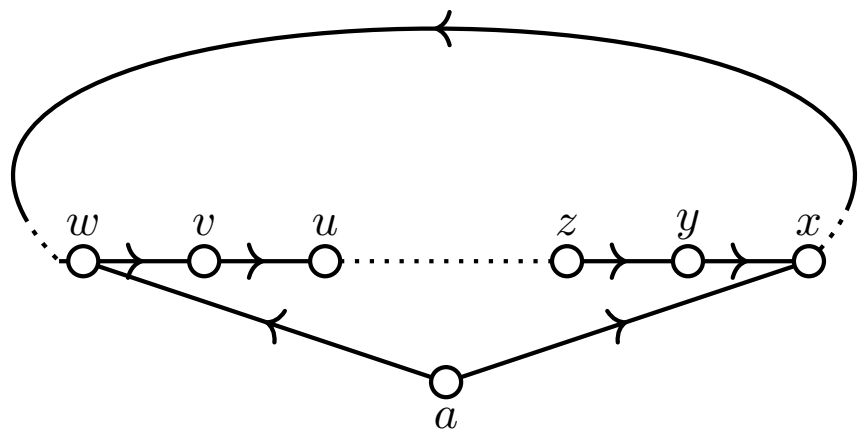
\begin{figure}[h!]
\centering
\begin{tikzpicture}[decoration={markings, mark=at position 0.5 with {\arrow{>}}}, scale=0.8, every node/.style={scale=0.8}]
\draw[thick] (-3,0) edge[postaction={decorate}] (-2,0) (-2,0) edge[postaction={decorate}] (-1,0) (1,0) edge[postaction={decorate}] (2,0) (2,0) edge[postaction={decorate}] (3,0) (3,0) edge[dash pattern=on 1pt off 2pt on 1pt off 2pt on 1pt off 2pt on 1pt off 2pt on 195pt off 2pt on 1pt off 2pt on 1pt off 2pt on 1pt off 2pt, postaction={decorate}, out=45, in=135, looseness=1.5] (-3.2,0) (-3.2,0) edge (-3,0) (0,-1) edge[postaction={decorate}] (-3,0) (0,-1) edge[postaction={decorate}] (3,0) (-1,0) edge[dotted] (1,0);
\draw[thick] (-3,0) node[uStyle] {} (-2,0) node[uStyle] {} (-1,0) node[uStyle] {} (1,0) node[uStyle] {} (2,0) node[uStyle] {} (3,0) node[uStyle] {} (0,-1) node[uStyle] {};
\draw[thick] (-3,0.3) node {$w$} (-2,0.3) node {$v$} (-1,0.3) node {$u$} (1,0.3) node {$z$} (2,0.3) node {$y$} (3,0.3) node {$x$} (0,-1.3) node {$a$};
\end{tikzpicture}  
\caption{The proof of Lemma~\ref{p4-lem}.}
\label{fig-p4}
\end{figure}

\begin{proof}
We prove the case when $a\in N^-(C)\setminus N^+[C]$ since the other case is similar. Let $C=c_1c_2\dots c_t$ for some $t\ge4$ and let $c_{i_1},c_{i_2},\dots,c_{i_k}$ be the neighbors of $a$ on $C$ with $i_1\le i_2\le \dots\le i_k$. Since $C$ is odd, there exist consecutive neighbors $w=c_{i_j}$ and $x=c_{i_{j+1}}$ of $a$ with $\ell(w\tos x)\ge3$, by pigeonhole (if $a$ has exactly one neighbor on $C$, then $w=x$). Let $v$ and $u$ come after $w$ on $C$ in that order, and let $y$ and $z$ precede $x$ on $C$ in that order; see Figure~\ref{fig-p4}. Note that $\{y,z,u,v\}$ is possibly a multiset. Since $w$ and $x$ are consecutive neighbors of $a$ on $C$, the edges $au$ and $az$ do not exist. Now $\{a,w,v,u\}$ and $\{a,z,y,x\}$ form an induced directed $P_4$ and the induced oriented path $z\to y\to x\from a$, respectively.
\end{proof}

\begin{obs}
\label{obs-max-deg}
It is not too hard to show that the directed cycles of a digraph with maximum in-degree 1 are all (vertex-)disjoint\footnote{Consider two directed cycles $C_1$ and $C_2$ in such a digraph. Suppose $C_1$ and $C_2$ share a vertex $u$. Follow the vertices going backwards from $u$ on both cycles. Since $C_1$ and $C_2$ do not share the same set of edges, at some point, some vertex $v$ (possibly $v=u$) on both cycles will have in-neighbor $x$ on $C_1$ and in-neighbor $y$ on $C_2$ with $x\neq y$. Such $v$ has in-degree at least 2, a contradiction.}. Therefore, such a digraph is 2-dichoosable (so, also 2-dicolorable). Similarly, a digraph with maximum out-degree 1 is 2-dichoosable.
\end{obs}


Given a digraph $D$, let $D^R$ denote the digraph with the reverse orientation of $D$. Note that for every digraph $H$, the class of $H$-free digraphs is $\dchi$-bounded if and only if the class of $H^R$-free digraphs is $\dchi$-bounded. This is because $\dchi$ is defined in terms of directed cycles, which are preserved under reversing edges. Moreover, given a graph $G$, some orientations of $G$ might be symmetrically equivalent to others. For example, let $P_5=v_1v_2\dots v_5$. The following two orientations of $P_5$ are the same: $v_1\to v_2\to v_3\to v_4\from v_5$ and $v_1\to v_2\from v_3\from v_4\from v_5$. 

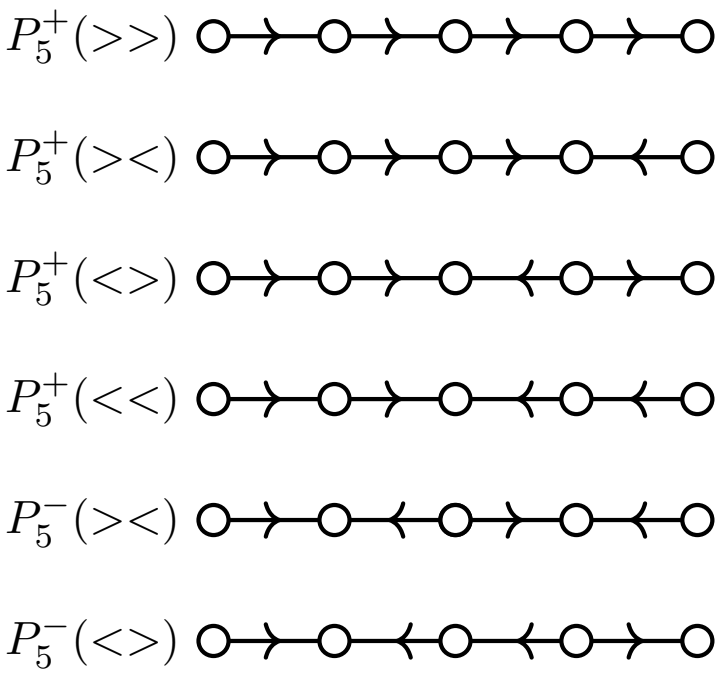
\begin{figure}[!h]
\centering
\begin{tikzpicture}[decoration={markings, mark=at position 0.5 with {\arrow{>}}}, scale=0.8, every node/.style={scale=0.8}]
\draw[thick] (0,0) node[uStyle] {} edge[postaction={decorate}] (1,0) (1,0) node[uStyle] {} edge[postaction={decorate}] (2,0) (2,0) node[uStyle] {} edge[postaction={decorate}] (3,0) (3,0) node[uStyle] {} edge[postaction={decorate}] (4,0) (4,0) node[uStyle] {} (-1,0) node {$P_5^+(>>)$}; 
\draw[thick] (0,-1) node[uStyle] {} edge[postaction={decorate}] (1,-1) (1,-1) node[uStyle] {} edge[postaction={decorate}] (2,-1) (2,-1) node[uStyle] {} edge[postaction={decorate}] (3,-1) (4,-1) node[uStyle] {} edge[postaction={decorate}] (3,-1) (3,-1) node[uStyle] {} (-1,-1) node {$P_5^+(><)$}; 
\draw[thick] (0,-2) node[uStyle] {} edge[postaction={decorate}] (1,-2) (1,-2) node[uStyle] {} edge[postaction={decorate}] (2,-2) (3,-2) edge[postaction={decorate}] (2,-2) (3,-2) node[uStyle] {} edge[postaction={decorate}] (4,-2) (4,-2) node[uStyle] {} (2,-2) node[uStyle] {} (-1,-2) node {$P_5^+(<>)$}; 
\draw[thick] (0,-3) node[uStyle] {} edge[postaction={decorate}] (1,-3) (1,-3) node[uStyle] {} edge[postaction={decorate}] (2,-3) (3,-3) edge[postaction={decorate}] (2,-3) (4,-3) node[uStyle] {} edge[postaction={decorate}] (3,-3) (2,-3) node[uStyle] {} (3,-3) node[uStyle] {} (-1,-3) node {$P_5^+(<<)$}; 
\draw[thick] (0,-4) node[uStyle] {} edge[postaction={decorate}] (1,-4) (2,-4) node[uStyle] {} edge[postaction={decorate}] (1,-4) (2,-4) node[uStyle] {} edge[postaction={decorate}] (3,-4) (4,-4) node[uStyle] {} edge[postaction={decorate}] (3,-4) (3,-4) node[uStyle] {} (1,-4) node[uStyle] {} (-1,-4) node {$P_5^-(><)$}; 
\draw[thick] (0,-5) node[uStyle] {} edge[postaction={decorate}] (1,-5) (2,-5) edge[postaction={decorate}] (1,-5) (3,-5) edge[postaction={decorate}] (2,-5) (3,-5) node[uStyle] {} edge[postaction={decorate}] (4,-5) (4,-5) node[uStyle] {} (1,-5) node[uStyle] {} (2,-5) node[uStyle] {} (-1,-5) node {$P_5^-(<>)$}; 
\end{tikzpicture}
\caption{The orientations of $P_5$ (up to symmetry and edge-reversals). The antidirected $P_5$ is $P_5^-(><)$.}
\label{path-figs}
\end{figure}

As a result, the only relevant orientations of $P_5$ up to symmetry and edge-reversals are the six orientations shown in Figure~\ref{path-figs}. Observe that the first four paths have their first two edges oriented right, while the last two paths have their first two edges oriented right-left. For ease of notation, we will use $P_5^+()$ for the former and $P_5^-()$ for the latter. The orientations on the last two edges will be depicted inside the parenthesis; see Figure~\ref{path-figs}.

\medskip
To prove Theorem~\ref{thm:main} for orientations of $P_5$, it suffices to prove the following lemma.

\begin{figure}[!h]
\centering
\begin{tikzpicture}[decoration={markings, mark=at position 0.5 with {\arrow{>}}}, scale=0.8, every node/.style={scale=0.8}]
\begin{scope}
\draw[thick] (0,0) edge[postaction={decorate}] (1,0) (2,0) edge[postaction={decorate}] (1,0) (2,0) edge[postaction={decorate}] (3,0) (0,0) edge[out=135, in=45, postaction={decorate}] (3,0) (0,0) node[uStyle] {} (1,0) node[uStyle] {} (2,0) node[uStyle] {} (3,0) node[uStyle] {} (1.5,-0.5) node {$J_1$};     
\end{scope}
\begin{scope}[xshift=6cm]
\draw[thick] (0,0) edge[postaction={decorate}] (1,0) (2,0) edge[postaction={decorate}] (1,0) (2,0) edge[postaction={decorate}] (3,0) (4,0) edge[postaction={decorate}] (3,0) (0,0) edge[out=135, in=45, postaction={decorate}] (4,0) (0,0) node[uStyle] {} (1,0) node[uStyle] {} (2,0) node[uStyle] {} (3,0) node[uStyle] {} (4,0) node[uStyle] {} (1.5,-0.5) node {$J_2$};     
\end{scope}
\begin{scope}[yshift=-3cm, xshift=-2cm]
\draw[thick] (0,0) edge[postaction={decorate}] (1,0) (1,0) edge[postaction={decorate}] (2,0) (2,0) edge[postaction={decorate}] (3,0) (3,0) edge[out=45, in=135, postaction={decorate}] (0,0) (0,0) node[uStyle] {} (1,0) node[uStyle] {} (2,0) node[uStyle] {} (3,0) node[uStyle] {} (1.5,-0.5) node {$J_3$};     
\end{scope}
\begin{scope}[yshift=-3cm, xshift=4cm]
\draw[thick] (0,0) edge[postaction={decorate}] (1,0) (1,0) edge[postaction={decorate}] (2,0) (3,0) edge[postaction={decorate}] (2,0) (0,0) edge[out=135, in=45, postaction={decorate}] (3,0) (0,0) node[uStyle] {} (1,0) node[uStyle] {} (2,0) node[uStyle] {} (3,0) node[uStyle] {} (1.5,-0.5) node {$J_4$};     
\end{scope}
\begin{scope}[yshift=-3cm, xshift=10cm]
\draw[thick] (0,0) edge[postaction={decorate}] (1,0) (1,0) edge[postaction={decorate}] (2,0) (2,0) edge[postaction={decorate}] (3,0) (0,0) edge[out=135, in=45, postaction={decorate}] (3,0) (0,0) node[uStyle] {} (1,0) node[uStyle] {} (2,0) node[uStyle] {} (3,0) node[uStyle] {} (1.5,-0.5) node {$J_5$};     
\end{scope}
\end{tikzpicture}
\caption{The forbidden $J$ digraphs in the Main Lemmas. If a subgraph of $D$, each $J$ digraph is implicitly induced $D$ since $D$ is triangle-free.}
\label{J-figs}
\end{figure}
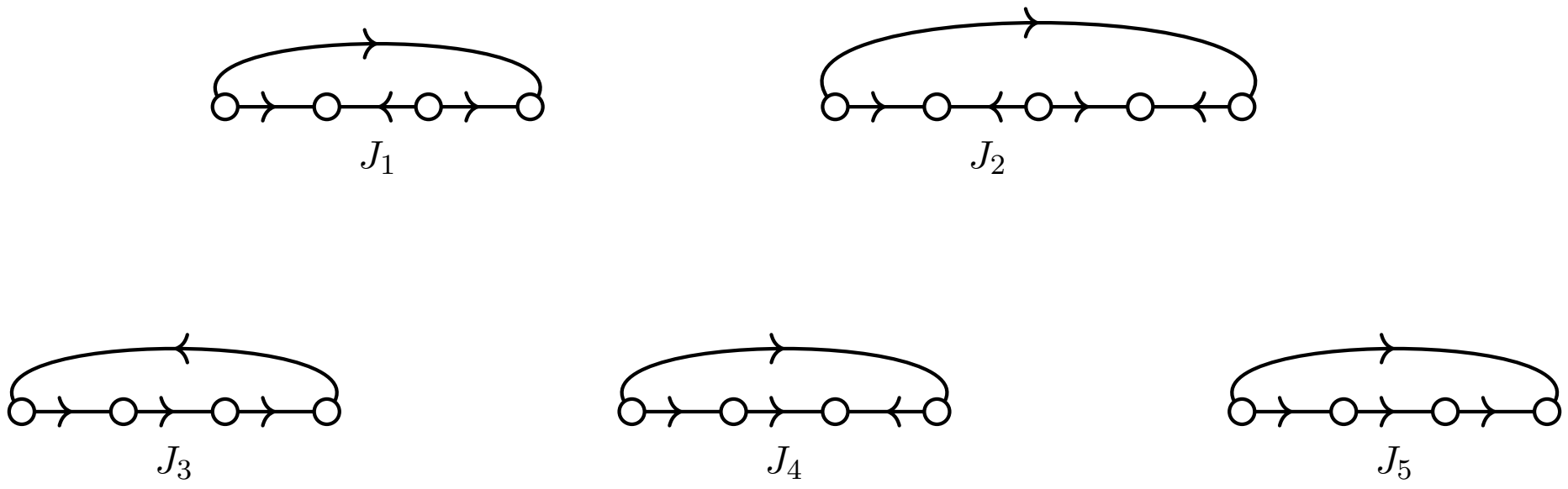

\begin{plem}
\label{p5-main-lem}
If $D$ is a $(K_3,\mathcal{H})$-free digraph, then:
\begin{itemize}
    \item[(a)] $\dchi(D)\leq23$ whenever $\mathcal{H}\in\{\{P_5^+(>>)\},\{P_5^+(><)\}\}$.
    \item[(b)] $\dchi(D)\leq23$ whenever $\mathcal{H}\in\{\{P_5^+(<>)\},\{P_5^+(<<)\}\}$
    \item[(c)] $\dchi(D)\leq 6$ whenever $\mathcal{H}=\{P_5^-(><),J_2,J_5\}$, where $J_2$ and $J_5$ are as shown in Figures~\ref{J-figs}.
    \item[(d)] $\dchi(D)\leq21$ whenever $\mathcal{H}=\{P_5^-(<>)\}$.
\end{itemize} 
\end{plem}

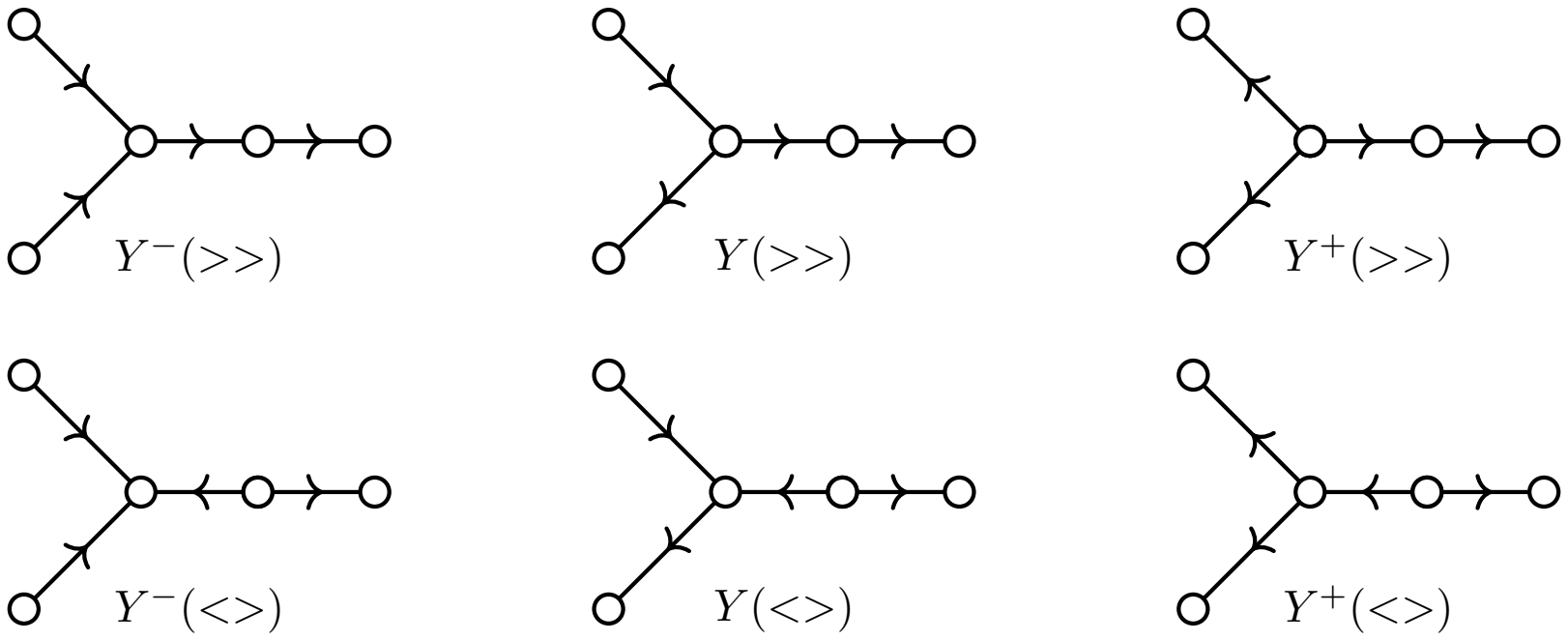
\begin{figure}[!h]
\centering
\begin{tikzpicture}[decoration={markings, mark=at position 0.5 with {\arrow{>}}}, scale=0.8, every node/.style={scale=0.8}]
\begin{scope}
\draw[thick] (0,1) node[uStyle] {} edge[postaction={decorate}] (1,0) (0,-1) node[uStyle] {} edge[postaction={decorate}] (1,0) (1,0) node[uStyle] {} edge[postaction={decorate}] (2,0) (2,0) node[uStyle] {} edge[postaction={decorate}] (3,0) (3,0) node[uStyle] {} (1.5,-1) node {$Y^-(>>)$}; 
\end{scope}
\begin{scope}[xshift=5cm]
\draw[thick] (0,1) node[uStyle] {} edge[postaction={decorate}] (1,0) (1,0) node[uStyle] {} edge[postaction={decorate}] (0,-1) (1,0) node[uStyle] {} edge[postaction={decorate}] (2,0) (2,0) node[uStyle] {} edge[postaction={decorate}] (3,0) (3,0) node[uStyle] {} (0,-1) node[uStyle] {} (1.5,-1) node {$Y(>>)$}; 
\end{scope}
\begin{scope}[xshift=10cm]
\draw[thick] (1,0) node[uStyle] {} edge[postaction={decorate}] (0,1) (1,0) node[uStyle] {} edge[postaction={decorate}] (0,-1) (1,0) node[uStyle] {} edge[postaction={decorate}] (2,0) (2,0) node[uStyle] {} edge[postaction={decorate}] (3,0) (3,0) node[uStyle] {} (0,1) node[uStyle] {} (0,-1) node[uStyle] {} (1.5,-1) node {$Y^+(>>)$}; 
\end{scope}
\begin{scope}[yshift=-3cm]
\draw[thick] (0,1) node[uStyle] {} edge[postaction={decorate}] (1,0) (0,-1) node[uStyle] {} edge[postaction={decorate}] (1,0) (2,0) node[uStyle] {} edge[postaction={decorate}] (1,0) (2,0) node[uStyle] {} edge[postaction={decorate}] (3,0) (3,0) node[uStyle] {} (1,0) node[uStyle] {} (1.5,-1) node {$Y^-(<>)$}; 
\end{scope}
\begin{scope}[yshift=-3cm, xshift=5cm]
\draw[thick] (0,1) node[uStyle] {} edge[postaction={decorate}] (1,0) (1,0) edge[postaction={decorate}] (0,-1) (2,0) node[uStyle] {} edge[postaction={decorate}] (1,0) (2,0) node[uStyle] {} edge[postaction={decorate}] (3,0) (3,0) node[uStyle] {} (1,0) node[uStyle] {} (0,-1) node[uStyle] {} (1.5,-1) node {$Y(<>)$}; 
\end{scope}
\begin{scope}[yshift=-3cm, xshift=10cm]
\draw[thick] (1,0) edge[postaction={decorate}] (0,1) (1,0)  edge[postaction={decorate}] (0,-1) (2,0) node[uStyle] {} edge[postaction={decorate}] (1,0) (2,0) node[uStyle] {} edge[postaction={decorate}] (3,0) (3,0) node[uStyle] {} (0,1) node[uStyle] {} (0,-1) node[uStyle] {} (1,0) node[uStyle] {} (1.5,-1) node {$Y^+(<>)$}; 
\end{scope}
\end{tikzpicture}
\caption{The orientations of $Y$ (up to symmetry and edge-reversals). The mixed orientations of $Y$ are $Y(>>)$ and $Y(<>)$.}
\label{y-figs}
\end{figure}

Similarly, the only relevant orientations of $Y$ up to symmetry and edge-reversals are the six orientations shown in Figure~\ref{y-figs}. Observe that the two left-most vertices are either both in-neighbors, both out-neighbors, or an in-neighbor and an out-neighbor of the vertex with degree 3. For ease of notation, we will use $Y^-()$ for the first case, $Y^+()$ for the second case, and $Y()$ for the third case. The orientations on the last two edges will be depicted inside the parenthesis; see Figure~\ref{y-figs}.

\medskip
To prove Theorem~\ref{thm:main} for orientations of $Y$, it suffices to prove the following lemma.

\begin{ylem}
\label{y-main-lem}
If $D$ is a $(K_3,\mathcal{H})$-free digraph, then:
\begin{itemize}
    \item[(a)] $\dchi(D)\leq 21$ whenever $\mathcal{H}\in\{\{Y(>>)\}, \{ Y(<>)\}\}$.
    \item[(b)] $\dchi(D)\leq 3$ whenever $\mathcal{H}=\{Y^-(>>), J_3\}$, where $J_3$ is a directed 4-cycle as shown in Figure~\ref{J-figs}.
    \item[(c)] $\dchi(D)\leq 7$ whenever $\mathcal{H}=\{Y^+(>>), J_5\}$, where $J_5$ is as shown in Figure~\ref{J-figs}.
    \item[(d)] $\dchi(D)\leq 23$ whenever $\mathcal{H}\in\{\{Y^-(<>), J_5\}, \{Y^+(<>), J_4\}\}$,  where $J_4$ and $J_5$ are as shown in Figure~\ref{J-figs}.
\end{itemize} 
\end{ylem}

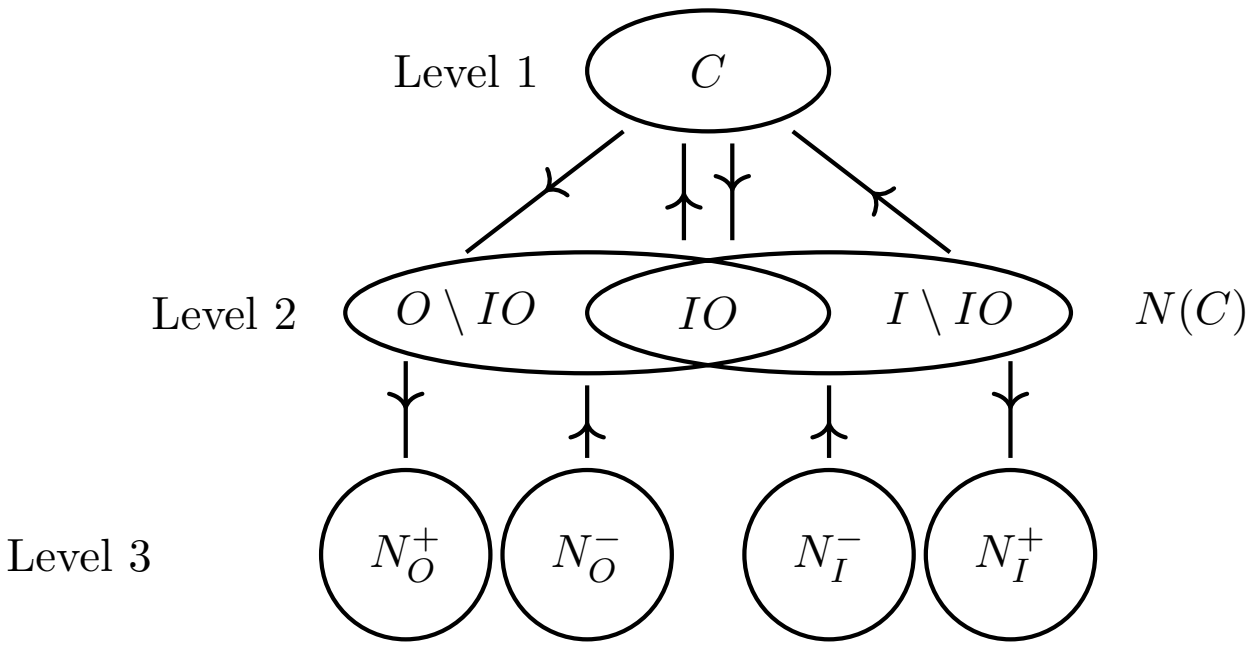
\begin{figure}[h!]
\centering
\begin{tikzpicture}[decoration={markings, mark=at position 0.5 with {\arrow{>}}}, scale=0.8, every node/.style={scale=0.8}]
\draw[thick] (0,0) ellipse (1cm and 0.5cm) (0,0) node {$C$} (-2,0) node {Level 1};
\draw[thick] (-1,-2) ellipse (2cm and 0.5cm) (1,-2) ellipse (2cm and 0.5cm) (-2,-2) node {$O\setminus IO$} (0,-2) node {$IO$} (2,-2) node {$I\setminus IO$} (4,-2) node {$N(C)$} (-4,-2) node {Level 2};
\draw[thick] (-2.5,-4) circle (0.7cm) (-1,-4) circle (0.7cm) (-2.5,-4) node {$N_O^+$} (-1,-4) node {$N_O^-$} (2.5,-4) circle (0.7cm) (1,-4) circle (0.7cm) (2.5,-4) node {$N_I^+$} (1,-4) node {$N_I^-$} (-5.2,-4) node {Level 3};
\draw[thick] (0.2,-0.6) edge[postaction={decorate}] (0.2,-1.4) (-0.2,-1.4) edge[postaction={decorate}] (-0.2,-0.6) (-0.7,-0.5) edge[postaction={decorate}] (-2,-1.5) (2,-1.5) edge[postaction={decorate}] (0.7,-0.5) (-2.5,-2.4) edge[postaction={decorate}] (-2.5,-3.2) (-1,-3.2) edge[postaction={decorate}] (-1,-2.6) (2.5,-2.4) edge[postaction={decorate}] (2.5,-3.2) (1,-3.2) edge[postaction={decorate}] (1,-2.6);
\end{tikzpicture}
\caption{The structure of most (semi-)dipolar sets in the paper. Level 1: A shortest-length odd directed cycle of $D$. Level 2: The neighborhood of $C$. Level 3: The remaining neighborhoods of Level 2 vertices. The arrows show the relevant arc-directions from one set to another. Other arcs and/or possible intersections between Level 3 sets are omitted to avoid clutter.}
\label{sets}
\end{figure}

In what follows, let $D$ be a $(K_3,\mathcal{H})$-free digraph where $\mathcal{H}$ is one of the sets from the two Main Lemmas. 
If $D$ does not contain an odd directed cycle, then $\dchi(D)\le2$, by Lemma~\ref{odd-cycle-lem}. So, assume $C$ is an odd directed cycle of $D$ of shortest length. Denote by $c_1,c_2,\dots,c_t$ the vertices of $C$ in cyclic order. We will often use $C$ to denote $V(C)$. Let $O=N^+(C)\setminus C$, $I=N^-(C)\setminus C$, and $IO=O\cap I$. Furthermore, let $N^+_S=N^+(S)\setminus N[C]$ and $N^-_S=N^-(S)\setminus N[C]$ where $S\in \{O,I\}$; see Figure~\ref{sets}. In most cases, our (semi-)dipolar set will consist of a combination of the sets in Figure~\ref{sets}.

Before proving the two Main Lemmas, we first show that the dichromatic number of $IO$ is bounded regardless of $\mathcal{H}$.\medskip

\begin{lem}
\label{IO-color}
$\dchi(D[IO])\leq12$.
\end{lem}

\begin{proof}
Let $P=C\setminus\{c_1,c_2,c_3,c_4\}$ and $IO'=IO\setminus N(\{c_1,c_2,c_3,c_4\})$. For every $v\in IO'$, denote by $f^+_v$ (resp. $f^-_v$) the smallest index such that $c_{f^+_v}$ (resp. $c_{f^-_v}$) is an out-neighbor (resp. in-neighbor) of $v$ on $P$. Moreover, for each $i\in[2]$, let $S_i=\{v\in IO': f^-_v\equiv i \text{ mod } 2\}$. Let $\sigma_i$ be an ordering of $S_i$ by increasing value of $f^-$ (with ties broken arbitrarily), and let $\sigma^{rev}_i$ be the reverse of $\sigma_i$. Finally, let $S_i^1=\{v\in S_i: f^-_v>f^+_v\}$ and $S_i^2=\{v\in S_i: f^-_v<f^+_v\}$. Clearly, $S_i^1\cap S_i^2=\emptyset$; also, $S_i^1\cup S_i^2=S_i$, since $D$ has no directed 2-cycles. 

\begin{claim}
\label{IO-color-1}
For each $i\in[2]$, we have $\dchi(D[S_i^1])\leq2$.
\end{claim}

\begin{proof}[Proof of Claim~\ref{IO-color-1}]
Assume $\dchi(D[S_i^1])>2$. Consider the restriction of $\sigma_i$ to $S_i^1$. By Lemma~\ref{backward-path-lem}, there exist $u,v,w\in S_i^1$ that form a backward directed path of length 2 in $\sigma_i$, i.e., $u\to v$, $v\to w$, and $f^-_u\ge f^-_v\ge f^-_w$. Note that $f^-_u\neq f^-_v$ and $f^-_v\neq f^-_w$ since $D$ is $K_3$-free. By the definition of $S_i$, each of the paths $c_{f^-_w}\tos c_{f^-_v}$ and $c_{f^-_v}\tos c_{f^-_u}$ is even; see Figure~\ref{fig-IO-lemmas}(a). Moreover, by the definition of $S_i^1$, we have $f^-_w>f^+_w$. Let $C_1$ and $C_2$ be the cycles $c_{f^+_w}\tos c_{f^-_v}\to v\to w\to c_{f^+_w}$ and $c_{f^+_w}\tos c_{f^-_u}\to u\to v\to w\to c_{f^+_w}$, respectively. Depending on the parity of the length of $c_{f^+_w}\tos c_{f^-_w}$, either $C_1$ or $C_2$ is odd. Furthermore, both $C_1$ and $C_2$ are shorter than $C$ since they do not include any vertex in $\{c_1,c_2,c_3,c_4\}$. So, there is a directed odd cycle which is shorter than $C$, a contradiction. Thus, $\dchi(D[S_i^1])\le2$.
\end{proof}

\begin{claim}
\label{IO-color-2}
For each $i\in[2]$, we have $\dchi(D[S_i^2])\leq2$.
\end{claim}

\begin{proof}[Proof of Claim~\ref{IO-color-2}]
The proof is a mirrored version of the proof of Claim~\ref{IO-color-1}. Assume $\dchi(D[S_i^2])>2$. Consider the restriction of $\sigma^{rev}_i$ to $S_i^2$. By Lemma~\ref{backward-path-lem}, there exist $u,v,w\in S_i^2$ that form a backward directed path of length 2 in $\sigma^{rev}_i$, i.e., $u\to v$, $v\to w$, and $f^-_u\le f^-_v\le f^-_w$. As before, $f^-_u\neq f^-_v$ and $f^-_v\neq f^-_w$ since $D$ is $K_3$-free. By the definition of $S_i$, each of the paths $c_{f^-_u}\tos c_{f^-_v}$ and $c_{f^-_v}\tos c_{f^-_w}$ is even; see Figure~\ref{fig-IO-lemmas}(b). Moreover, by the definition of $S_i^2$, we have $f^-_w<f^+_w$. Let $C_1$ and $C_2$ be the cycles $c_{f^+_w}\tos c_{f^-_v}\to v\to w\to c_{f^+_w}$ and $c_{f^+_w}\tos c_{f^-_u}\to u\to v\to w\to c_{f^+_w}$, respectively. Since $C$ is odd, the lengths of $c_{f^+_w}\tos c_{f^-_u}$ and $c_{f^-_w}\tos c_{f^+_w}$ have opposite parities. Depending on these parities, either $C_1$ or $C_2$ is odd. Furthermore, both $C_1$ and $C_2$ are shorter than $C$ since they do not include any vertex in $\{c_{f^-_w-1},c_{f^-_w},c_{f^-_w+1}\}$ ($C_2$ also does not include $c_{f^-_v}$). So, there is a directed odd cycle which is shorter than $C$, a contradiction. Thus, $\dchi(D[S_i^2])\le2$.
\end{proof}

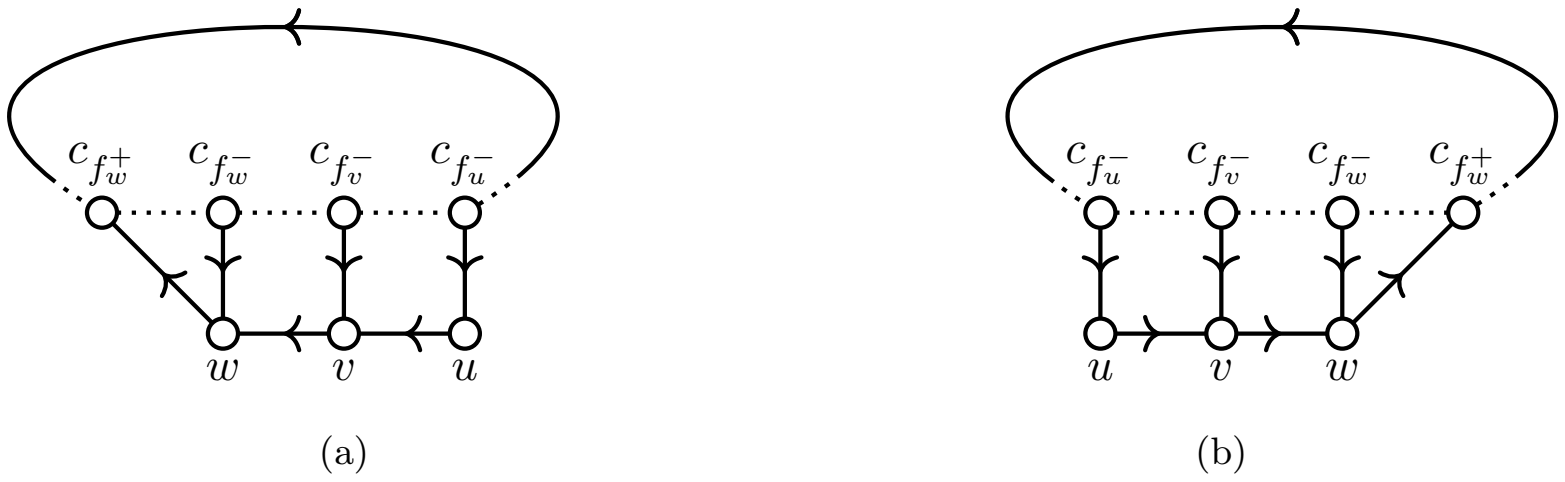
\begin{figure}[h!]
\begin{subfigure}{0.4\textwidth}
\centering
\begin{tikzpicture}[decoration={markings, mark=at position 0.5 with {\arrow{>}}}, scale=0.8, every node/.style={scale=0.8}]
\draw[thick] (-2,0) edge[dotted] (-1,0) (-1,0) edge[dotted] (0,0) (0,0) edge[dotted] (1,0) (1,0) edge[dash pattern=on 1pt off 2pt on 1pt off 2pt on 1pt off 2pt on 1pt off 2pt on 145pt off 2pt on 1pt off 2pt on 1pt off 2pt on 1pt off 2pt, postaction={decorate}, out=30, in=150, looseness=3.5, postaction={decorate}] (-2,0);
\draw[thick] (-1,-1) edge[postaction={decorate}] (-2,0) (-1,0) edge[postaction={decorate}] (-1,-1) (0,0) edge[postaction={decorate}] (0,-1) (1,0) edge[postaction={decorate}] (1,-1) (1,-1) edge[postaction={decorate}] (0,-1) (0,-1) edge[postaction={decorate}] (-1,-1);
\draw[thick] (-2,0) node[uStyle] {} (-1,0) node[uStyle] {} (0,0) node[uStyle] {} (1,0) node[uStyle] {} (-1,-1) node[uStyle] {} (0,-1) node[uStyle] {} (1,-1) node[uStyle] {} (-2,0.4) node {$c_{f^+_w}$} (-1,0.4) node {$c_{f^-_w}$} (0,0.4) node {$c_{f^-_v}$} (1,0.4) node {$c_{f^-_u}$} (-1,-1.3) node {$w$} (0,-1.3) node {$v$} (1,-1.3) node {$u$}; 
\draw[thick] (0,-2) node {\footnotesize{(a)}};
\end{tikzpicture}
\end{subfigure}%
\begin{subfigure}{0.4\textwidth}
\centering
\begin{tikzpicture}[decoration={markings, mark=at position 0.5 with {\arrow{>}}}, scale=0.8, every node/.style={scale=0.8}]
\draw[thick] (2,0) edge[dotted] (1,0) (-1,0) edge[dotted] (0,0) (0,0) edge[dotted] (1,0) (2,0) edge[dash pattern=on 1pt off 2pt on 1pt off 2pt on 1pt off 2pt on 1pt off 2pt on 145pt off 2pt on 1pt off 2pt on 1pt off 2pt on 1pt off 2pt, postaction={decorate}, out=30, in=150, looseness=3.5, postaction={decorate}] (-1,0);
\draw[thick] (1,-1) edge[postaction={decorate}] (2,0) (-1,0) edge[postaction={decorate}] (-1,-1) (0,0) edge[postaction={decorate}] (0,-1) (1,0) edge[postaction={decorate}] (1,-1) (-1,-1) edge[postaction={decorate}] (0,-1) (0,-1) edge[postaction={decorate}] (1,-1);
\draw[thick] (2,0) node[uStyle] {} (-1,0) node[uStyle] {} (0,0) node[uStyle] {} (1,0) node[uStyle] {} (-1,-1) node[uStyle] {} (0,-1) node[uStyle] {} (1,-1) node[uStyle] {} (2,0.4) node {$c_{f^+_w}$} (-1,0.4) node {$c_{f^-_u}$} (0,0.4) node {$c_{f^-_v}$} (1,0.4) node {$c_{f^-_w}$} (-1,-1.3) node {$u$} (0,-1.3) node {$v$} (1,-1.3) node {$w$}; 
\draw[thick] (0,-2) node {\footnotesize{(b)}};
\end{tikzpicture} 
\end{subfigure}
\caption{(a) The proof of Claim~\ref{IO-color-1}. (b) The proof of Claim~\ref{IO-color-2}.}
\label{fig-IO-lemmas}
\end{figure}

So, $\dchi(D[IO'])\leq8$, by Claims~\ref{IO-color-1} and~\ref{IO-color-2}. Since $D$ is $K_3$-free, $N(c_i)$ is independent for each $i\in[4]$; therefore, $N(c_i)$ is 1-dicolorable. Thus, $\dchi(D[IO])\le 12$.
\end{proof}

\section{Forbidding Orientations of $P_5$}\label{sec2}

We first show that the existence of a certain configuration $J_1$ in $D$ when $\mathcal{H}=\{P_5^-(><),J_2,J_5\}$ gives rise to a simple semi-dipolar set that is trivially dicolorable. Let $J_1$ be a digraph with vertices $x_1,x_2,x_3,x_4$ and arcs forming $x_1\from x_2\to x_3\from x_4\to x_1$; see Level 1 in Figure~\ref{fig-J1}.

\begin{lem}
\label{lem-J1-a}
If $\mathcal{H}=\{P_5^-(><),J_2,J_5\}$ and $D$ contains $J_1$ as a subgraph, then $\dchi(D)\le6$. 
\end{lem}

\begin{proof}
We will often use $J_1$ to denote $V(J_1)$. Let $S_2=N^+(x_2)\setminus J_1$, let $N_2=N^-(S_2)\setminus (J_1\cup S_2)$, and let $M_2=N^+(N_2)\setminus(J_1\cup S_2\cup N_2)$. Now let $S=J_1\cup S_2\cup N_2\cup M_2$. 

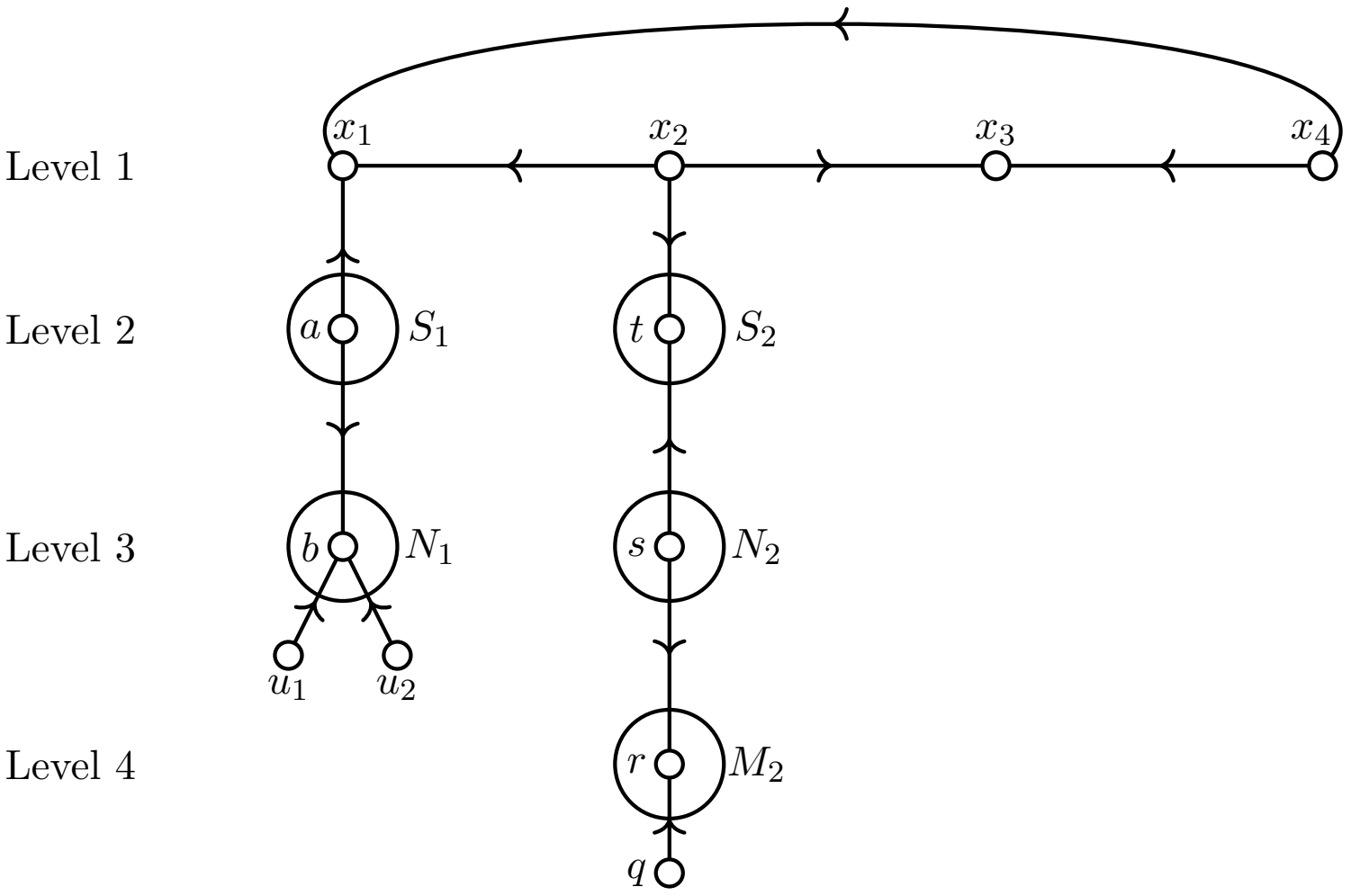
\begin{figure}[h!]
\centering
\begin{tikzpicture}[decoration={markings, mark=at position 0.5 with {\arrow{>}}}, scale=0.8, every node/.style={scale=0.8}]
\draw[thick] (5,0) edge[postaction={decorate}] (2,0) (5,0) edge[postaction={decorate}] (8,0) (11,0) edge[postaction={decorate}] (8,0) (11,0) edge[postaction={decorate}, out=45, in=135, looseness=0.7] (2,0) (2,-1.5) edge[postaction={decorate}] (2,0) (2,-1.5) edge[postaction={decorate}] (2,-3.5) (5,0) edge[postaction={decorate}] (5,-1.5) (5,-3.5) edge[postaction={decorate}] (5,-1.5) (5,-3.5) edge[postaction={decorate}] (5,-5.5) (5,-6.5) edge[postaction={decorate}] (5,-5.5) (1.5,-4.5) edge[postaction={decorate}] (2,-3.5) (2.5,-4.5) edge[postaction={decorate}] (2,-3.5);
\draw[thick] (2,-1.5) circle (0.5cm) (5,-1.5) circle (0.5cm) (2,-3.5) circle (0.5cm) (5,-3.5) circle (0.5cm) (5,-5.5) circle (0.5cm);
\draw[thick] (2,0) node[uStyle] {} (5,0) node[uStyle] {} (8,0) node[uStyle] {} (11,0) node[uStyle] {} (1.5,-4.5) node[uStyle] {} (2.5,-4.5) node[uStyle] {} (2,-1.5) node[uStyle] {} (2,-3.5) node[uStyle] {} (5,-1.5) node[uStyle] {} (5,-3.5) node[uStyle] {} (5,-5.5) node[uStyle] {} (5,-6.5) node[uStyle] {} (1.7,-1.5) node {$a$} (1.7,-3.5) node {$b$} (1.5,-4.8) node {$u_1$} (2.5,-4.8) node {$u_2$} (4.7,-1.5) node {$t$} (4.7,-3.5) node {$s$} (4.7,-5.5) node {$r$} (4.7,-6.5) node {$q$} (2.8,-1.5) node {$S_1$} (5.8,-1.5) node {$S_2$} (2.8,-3.5) node {$N_1$} (5.8,-3.5) node {$N_2$} (5.8,-5.5) node {$M_2$} (2.1,0.3) node {$x_1$} (5,0.3) node {$x_2$} (8,0.3) node {$x_3$} (10.9,0.3) node {$x_4$} (-0.5,0) node {Level 1} (-0.5,-1.5) node {Level 2} (-0.5,-3.5) node {Level 3} (-0.5,-5.5) node {Level 4}; 
\end{tikzpicture} 
\caption{Level 1 shows the digraph $J_1$. The dipolar set $S$ in Lemma~\ref{lem-J1-a} is the union of $J_1,S_2,N_2,M_2$. The dipolar set $S$ in Lemma~\ref{lem-J1-b} is the union of $J_1,S_1,N_1$.}
\label{fig-J1}
\end{figure}

\begin{claim}
\label{claim-J1-a-dipolar}
$S$ is a semi-dipolar set of $D$.
\end{claim}

\begin{proof}[Proof of Claim~\ref{claim-J1-a-dipolar}] 
Observe that $S_2$ is 0-in-safe in $S$, while $N_2\cup\{x_2\}$ is 0-out-safe in $S$. Moreover, $\{x_1,x_3,x_4\}$ is bad in $S$. Recall that $J_2$ and $J_5$ cannot appear as subgraphs in $D$ since such subgraphs are implicitly induced by forbidding $K_3$.

It suffices to show that $M_2$ is 0-in-safe in $J_1\cup S_2\cup N_2$. To see this, suppose there exists $r\in M_2$ such that $q\in N^-(r)\setminus(J_1\cup S_2\cup N_2)$. Let $s\to r$ with $s\in N_2$, and $s\to t$ with $t\in S_2$; see Figure~\ref{fig-J1}. Observe that $x_2\not\to r$ and $x_2\not\to q$ since $r,q\not\in S_2$. Similarly, $q\not\to t$ since $q\not\in N_2$. Moreover, $r\not\to x_2$ and $t\not\to q$; otherwise, $r\from s\to t\from x_2\from r$ and $q\to r\from s\to t\to q$, respectively, form $J_5$. Further, $q\not\to x_2$; otherwise, $q\to r\from s\to t\from x_2\from q$ forms $J_2$. Since $D$ is $K_3$-free, $qs$, $rt$, and $sx_2$ do not exist. So, $q\to r\from s\to t\from x_2$ forms an induced $P_5^-(><)$, a contradiction. 
\end{proof}

\begin{claim}
\label{claim-J1-a-color}
$\dchi(D[S\setminus\{x_1,x_3,x_4\}])\le3$.
\end{claim}

\begin{proof}[Proof of Claim~\ref{claim-J1-a-color}]
Since $M_2$ is 0-in-safe in $J_1\cup S_2\cup N_2$, it is independent. In addition, $N_2$ is independent. To see this, suppose $u_1,u_2\in N_2$ with $u_1\to u_2$, and let $v_1$ and $v_2$ be the out-neighbors of $u_1$ and $u_2$ in $S_2$, respectively. Note that $v_1\neq v_2$ since $K_3$ is forbidden. Now $u_1\to u_2\to v_2\from x_2\to v_1\from u_1$ forms $J_2$, a contradiction. Finally, $S_2$ is independent since $D$ is $K_3$-free. Therefore, $S_2$, $M_2$, and $N_2$ are each 1-dicolorable. Clearly, $x_2$ can be colored with the same color used on $N_2$ since $N_2$ is independent. Thus, $\dchi(D[S\setminus\{x_1,x_3,x_4\}])\le1+1+1=3$. 
\end{proof}

Since each color is used on a 0-in-safe or 0-out-safe set, and the set of bad vertices satisfies $|\{x_1,x_3,x_4\}|=3$, we are done by Lemma~\ref{semi-dipolar-lem}.
\end{proof}

Similarly, a certain configuration $J_2$ in $D$ provides a dipolar set that is easy to dicolor when $\mathcal{H}=\{P_5^-(<>)\}$. Let $J_2$ be a digraph with vertices $x_1,x_2,x_3,x_4,x_5$ and arcs forming $x_1\from x_2\from x_3\to x_4\from x_5\to x_1$; see Level 1 in Figure~\ref{fig-J2}. 

\begin{lem}
\label{lem-J2}
If $\mathcal{H}=\{P_5^-(<>)\}$ and $D$ contains $J_2$ as a subgraph, then $\dchi(D)\le10$. 
\end{lem}

\begin{proof}
We will often use $J_2$ to denote $V(J_2)$. For each $i\in[5]$, let $S^+_i=N^+(x_i)\setminus(J_2\cup\bigcup_{j>i}N(x_j))$ and $S^-_i=N^-(x_i)\setminus(J_2\cup\bigcup_{j>i}N(x_j))$. Observe that $\bigcup_{i\in[5]}(S^+_i\cup S^-_i)=N(J_2)\setminus J_2$. For each $i\in[5]$, let $N^+_i=\{v\in N^+(S^+_i)\setminus N[J_2]\}$ and $N^-_i=\{v\in N^-(S^-_i)\setminus N[J_2]\}$. Let $S=N[J_2]\cup N^-_1\cup N^-_2\cup N^+_3\cup N^-_4\cup N^+_5$; see Figure~\ref{fig-J2}. 

\begin{figure}[h!]
\centering
\begin{tikzpicture}[decoration={markings, mark=at position 0.5 with {\arrow{>}}}, scale=0.8, every node/.style={scale=0.8}]
\draw[thick] (5,0) edge[postaction={decorate}] (2,0) (8,0) edge[postaction={decorate}] (5,0) (8,0) edge[postaction={decorate}] (11,0) (14,0) edge[postaction={decorate}] (11,0) (14,0) edge[postaction={decorate}, out=45, in=135, looseness=0.7] (2,0) (1.2,-1) edge[postaction={decorate}] (2,0) (2,0) edge[postaction={decorate}] (2.8,-1) (4.2,-1) edge[postaction={decorate}] (5,0) (5,0) edge[postaction={decorate}] (5.8,-1) (7.2,-1) edge[postaction={decorate}] (8,0) (8,0) edge[postaction={decorate}] (8.8,-1) (10.2,-1) edge[postaction={decorate}] (11,0) (11,0) edge[postaction={decorate}] (11.8,-1) (13.2,-1) edge[postaction={decorate}] (14,0) (14,0) edge[postaction={decorate}] (14.8,-1) (1.2,-3) edge[postaction={decorate}] (1.2,-2) (4.2,-3) edge[postaction={decorate}] (4.2,-2) (8.8,-2) edge[postaction={decorate}] (8.8,-3) (10.2,-3) edge[postaction={decorate}] (10.2,-2) (14.8,-2) edge[postaction={decorate}] (14.8,-3);
\draw[thick] (1.2,-1.5) circle (0.5cm) (2.8,-1.5) circle (0.5cm) (4.2,-1.5) circle (0.5cm) (5.8,-1.5) circle (0.5cm) (7.2,-1.5) circle (0.5cm) (8.8,-1.5) circle (0.5cm) (10.2,-1.5) circle (0.5cm) (11.8,-1.5) circle (0.5cm) (13.2,-1.5) circle (0.5cm) (14.8,-1.5) circle (0.5cm) (1.2,-3.5) circle (0.5cm) (4.2,-3.5) circle (0.5cm) (8.8,-3.5) circle (0.5cm) (10.2,-3.5) circle (0.5cm) (14.8,-3.5) circle (0.5cm);
\draw[thick] (2,0) node[uStyle] {} (5,0) node[uStyle] {} (8,0) node[uStyle] {} (11,0) node[uStyle] {} (14,0) node[uStyle] {} (1.2,-1.5) node {$S^-_1$} (2.8,-1.5) node {$S^+_1$} (4.2,-1.5) node {$S^-_2$} (5.8,-1.5) node {$S^+_2$} (7.2,-1.5) node {$S^-_3$} (8.8,-1.5) node {$S^+_3$} (10.2,-1.5) node {$S^-_4$} (11.8,-1.5) node {$S^+_4$} (13.2,-1.5) node {$S^-_5$} (14.8,-1.5) node {$S^+_5$} (1.2,-3.5) node {$N^-_1$} (4.2,-3.5) node {$N^-_2$} (8.8,-3.5) node {$N^+_3$} (10.2,-3.5) node {$N^-_4$} (14.8,-3.5) node {$N^+_5$} (2.1,0.3) node {$x_1$} (5,0.3) node {$x_2$} (8,0.3) node {$x_3$} (11,0.3) node {$x_4$} (13.9,0.3) node {$x_5$} (-0.5,0) node {Level 1} (-0.5,-1.5) node {Level 2} (-0.5,-3.5) node {Level 3}; 
\end{tikzpicture} 
\caption{Level 1 shows the digraph $J_2$. The dipolar set $S$ in Lemma~\ref{lem-J2} is the union of the vertices in all three levels.}
\label{fig-J2}
\end{figure}
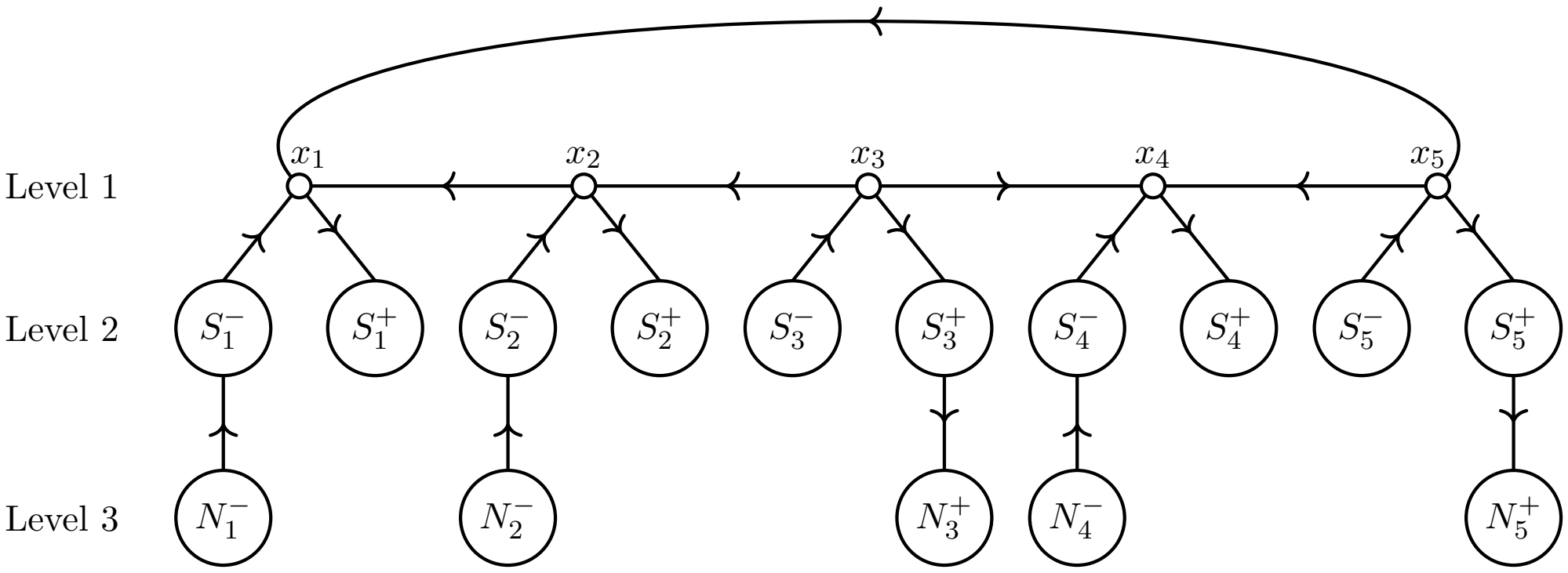

\begin{claim}
\label{claim-J2-dipolar}
$S$ is a dipolar set of $D$.
\end{claim}

\begin{proof}[Proof of Claim~\ref{claim-J2-dipolar}]
Observe that $J_2$, $S^+_3$, and $S^+_5$ are 0-out-safe in $S$, while $S^-_1$, $S^-_2$, and $S^-_4$ are 0-in-safe in $S$. We show that the remaining sets are either 0-out-safe or 0-in-safe in $N[J_2]$. 

Note that $N^-_1$ is 0-out-safe in $N[J_2]$. To see this, suppose that there exist $v\in N^-_1$ such that $u\in N^+(v)\setminus N[J_2]$. Let $v\to w$ with $w\in S^-_1$. Since $u,v\notin N(J_2)$, the edges $x_1u$, $x_2u$, and $x_2v$ do not exist. Since $D$ is $K_3$-free, $uw$, $x_1v$, and $x_2w$ do not exist. So, $u\from v\to w\to x_1\from x_2$ forms an induced $P_5^-(<>)$, a contradiction.

Similarly, $N^-_2$ is 0-out-safe in $N[J_2]$; otherwise we can form $P_5^-(<>)$ through $x_2\from x_3$. Further, $N^+_3$ is 0-in-safe in $N[J_2]$ (through $x_3\to x_4$), $N^-_4$ is 0-out-safe in $N[J_2]$ (through $x_4\from x_5$), and $N^+_5$ is 0-in-safe in $N[J_2]$ (through $x_5\to x_1$).

Next note that $S^+_1$ is 0-in-safe in $N[J_2]$. To see this, suppose there exists $y\in S^+_1$ such that $z\in N^-(y)\setminus N[J_2]$. Recall that $x_4y$ does not exist, by the definition of $S^+_1$. Since $z\notin N(J_2)$, the edges $x_4z$ and $x_5z$ do not exist. Since $D$ is $K_3$-free, $x_1z$, $x_5y$, and $x_1x_4$ do not exist. Now $z\to y\from x_1\from x_5\to x_4$ forms an induced $P_5^-(<>)$, a contradiction. 

Similarly, $S^+_2$ is 0-in-safe in $N[J_2]$; otherwise, we can form $P_5^-(<>)$ through $x_2\from x_3\to x_4$. Further, $S^-_3$ is 0-out-safe in $N[J_2]$ (through $x_3\to x_4\from x_5$). Since $D$ is $K_3$-free, any $v\in S^+_4$ (resp. $v\in S^-_5$) is nonadjacent to either $x_1$ or $x_2$ (resp. $x_2$ and $x_3$). So, $S^+_4$ is 0-in-safe in $N[J_2]$ (through $x_4\from x_5\to x_1$ or $x_4\from x_3\to x_2$), and $S^-_5$ is 0-out-safe in $N[J_2]$ (through $x_5\to x_1\from x_2$ or $x_5\from x_4\to x_3$). 
\end{proof}

\begin{claim}
\label{claim-J2-color}
$\dchi(D[S])\le10$.
\end{claim}

\begin{proof}[Proof of Claim~\ref{claim-J2-color}]
Since each of $N^-_1$, $N^-_2$, $N^+_3$, $N^-_4$, and $N^+_5$ is either 0-out-safe or 0-in-safe in $N[J_2]$, each set is independent. Since $D$ is $K_3$-free, $S^-_i\cup S^+_i$ is independent for each $i\in[5]$. In particular, each of these sets is 1-dicolorable. Clearly, $x_i$ can be colored with the same color used on $S^+_i\cup S^-_i$ for each $i\in[5]$. Thus, $\dchi(D[S])\le5+5=10$.
\end{proof}

Since each color is used on a 0-in-safe set or a 0-out-safe set, we are done by Lemma~\ref{dipolar-lem}.
\end{proof}

We are now ready to prove the \hyperref[p5-main-lem]{Main $P_5$ Lemma}. 

\begin{proof}[Proof of Main $P_5$ Lemma]

By the previous two lemmas, we may assume no copy of $J_1$ and $J_2$ appears in $D$ whenever $\mathcal{H}=\{P_5^-(><),J_2,J_5\}$ and $\mathcal{H}=\{P_5^-(<>)\}$, respectively. 
We now define the dipolar sets $S$ for the different cases of the lemma. Recall that $c_1,\dots,c_t$ are the vertices of $C$ in cyclic order and that $N^+_S=N^+(S)\setminus N[C]$ and $N^-_S=N^-(S)\setminus N[C]$ for every $S\in \{O,I\}$. 

\begin{definition}
\label{S-def-P5}
Define $S$ as follows (see Figure~\ref{fig-S-def-P5}):

\begin{itemize}
    \item[(a)] If $\mathcal{H}\in\{\{P_5^+(>>)\},\{P_5^+(><)\}\}$, then $S=N[C]\cup N^-_I$.
    \item[(b)] If $\mathcal{H}\in\{\{P_5^+(<>)\},\{P_5^+(<<)\}\}$, then $S=N[C]\cup N^-_O$.
    \item[(c)] If $\mathcal{H}=\{P_5^-(><),J_1,J_2,J_5\}$, then $S=C\cup I\cup I^+$ where $I^+=N^+(I)\setminus(C\cup I)$.
    \item[(d)] If $\mathcal{H}=\{P_5^-(<>),J_2\}$, then $S=N[C]\cup N^+_O\cup N^-_I$.
\end{itemize}    
\end{definition}

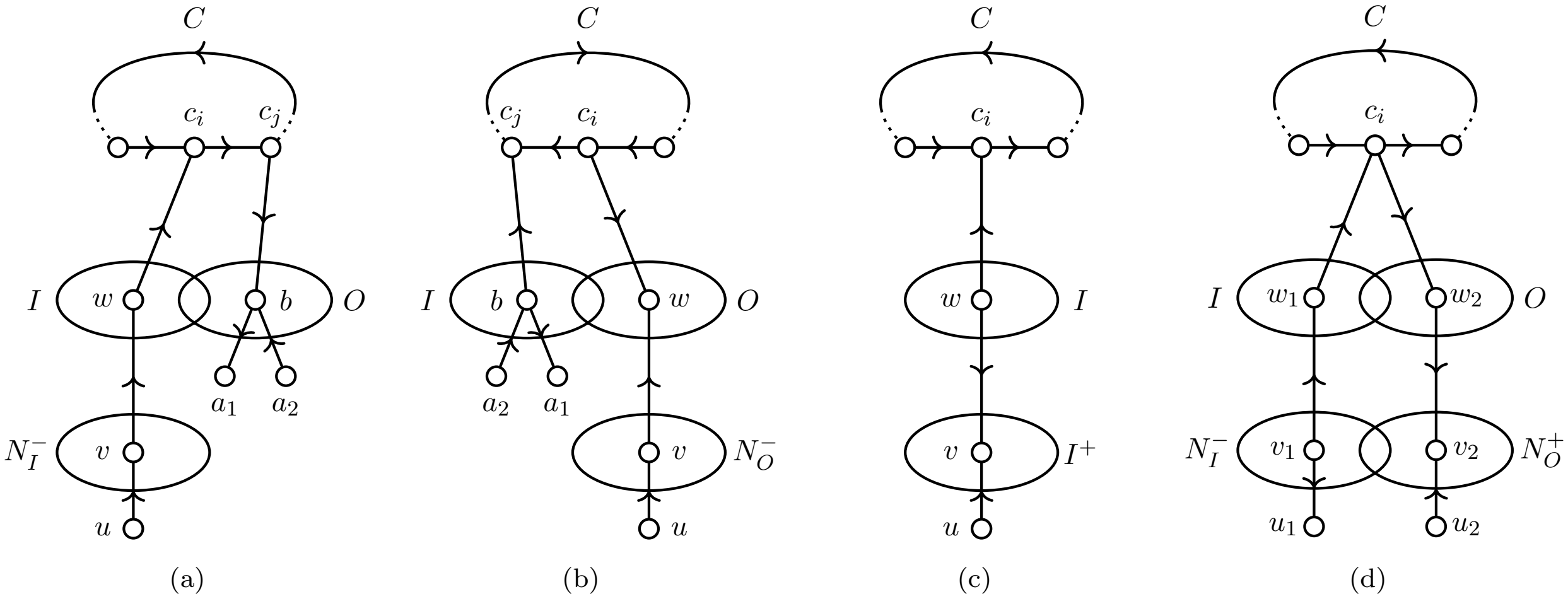
\begin{figure}[h!]
\centering
\begin{subfigure}{0.25\textwidth}
\centering
\begin{tikzpicture}[decoration={markings, mark=at position 0.5 with {\arrow{>}}}, scale=0.8, every node/.style={scale=0.8}]
\draw[thick] (0,0) edge[postaction={decorate}] (1,0) (-1,0) edge[postaction={decorate}] (0,0) (1,0) edge[dash pattern=on 1pt off 2pt on 1pt off 2pt on 1pt off 2pt on 1pt off 2pt on 80pt off 2pt on 1pt off 2pt on 1pt off 2pt on 1pt off 2pt, postaction={decorate}, out=45, in=135, looseness=3] (-1,0) (1,0) edge[postaction={decorate}] (0.8,-2) (-0.8,-2) edge[postaction={decorate}] (0,0) (-0.8,-4) edge[postaction={decorate}] (-0.8,-2) (-0.8,-5) edge[postaction={decorate}] (-0.8,-4) (0.8,-2) edge[postaction={decorate}] (0.4,-3) (1.2,-3) edge[postaction={decorate}] (0.8,-2);
\draw[thick] (-0.8,-2) ellipse (1cm and 0.5cm) (0.8,-2) ellipse (1cm and 0.5cm) (-0.8,-4) ellipse (1cm and 0.5cm) (0,0) node[uStyle] {} (-1,0) node[uStyle] {} (1,0) node[uStyle] {} (2.1,-2) node {$O$} (-2.1,-2) node {$I$} (-2.2,-4) node {$N^-_I$} (0,1.7) node {$C$} (-0.8,-2) node[uStyle] {} (-0.8,-4) node[uStyle] {} (-1.2,-2) node {$w$} (-1.2,-4) node {$v$} (0,0.4) node {$c_i$} (-0.8,-5) node[uStyle] {} (-1.2,-5) node {$u$} (0.8,-2) node[uStyle] {} (1.2,-2) node {$b$} (0.4,-3) node[uStyle] {} (1.2,-3) node[uStyle] {} (0.4,-3.4) node {$a_1$} (1.2,-3.4) node {$a_2$} (1,0.4) node {$c_j$};
\end{tikzpicture}
\caption{}
\end{subfigure}%
\begin{subfigure}{0.25\textwidth}
\centering
\begin{tikzpicture}[decoration={markings, mark=at position 0.5 with {\arrow{>}}}, scale=0.8, every node/.style={scale=0.8}]
\draw[thick] (1,0) edge[postaction={decorate}] (0,0) (0,0) edge[postaction={decorate}] (-1,0) (-1,0) edge[dash pattern=on 1pt off 2pt on 1pt off 2pt on 1pt off 2pt on 1pt off 2pt on 80pt off 2pt on 1pt off 2pt on 1pt off 2pt on 1pt off 2pt, postaction={decorate}, out=135, in=45, looseness=3] (1,0) (0,0) edge[postaction={decorate}] (0.8,-2) (-0.8,-2) edge[postaction={decorate}] (-1, 0) (0.8,-4) edge[postaction={decorate}] (0.8,-2) (0.8,-5) edge[postaction={decorate}] (0.8,-4) (-1.2,-3) edge[postaction={decorate}] (-0.8,-2) (-0.8,-2) edge[postaction={decorate}] (-0.4,-3);
\draw[thick] (-0.8,-2) ellipse (1cm and 0.5cm) (0.8,-2) ellipse (1cm and 0.5cm) (0.8,-4) ellipse (1cm and 0.5cm) (0,0) node[uStyle] {} (-1,0) node[uStyle] {} (1,0) node[uStyle] {} (2.1,-2) node {$O$} (-2.1,-2) node {$I$} (2.2,-4) node {$N^-_O$} (0,1.7) node {$C$} (0.8,-2) node[uStyle] {} (1.2,-2) node {$w$} (0.8,-4) node[uStyle] {} (1.2,-4) node {$v$} (0.8,-5) node[uStyle] {} (1.2,-5) node {$u$} (-0.8,-2) node[uStyle] {} (-1.2,-2) node {$b$} (-0.4,-3) node[uStyle] {} (-1.2,-3) node[uStyle] {} (-0.4,-3.4) node {$a_1$} (-1.2,-3.4) node {$a_2$} (0,0.4) node {$c_i$} (-1,0.4) node {$c_j$};
\end{tikzpicture}
\caption{}
\end{subfigure}%
\begin{subfigure}{0.25\textwidth}
\centering
\begin{tikzpicture}[decoration={markings, mark=at position 0.5 with {\arrow{>}}}, scale=0.8, every node/.style={scale=0.8}]
\draw[thick] (0,0) edge[postaction={decorate}] (1,0) (-1,0) edge[postaction={decorate}] (0,0) (1,0) edge[dash pattern=on 1pt off 2pt on 1pt off 2pt on 1pt off 2pt on 1pt off 2pt on 80pt off 2pt on 1pt off 2pt on 1pt off 2pt on 1pt off 2pt, postaction={decorate}, out=45, in=135, looseness=3] (-1,0) (0,-2) edge[postaction={decorate}] (0,0) (0,-2) edge[postaction={decorate}] (0,-4) (0,-5) edge[postaction={decorate}] (0,-4);
\draw[thick] (0,-2) ellipse (1cm and 0.5cm) (0,-4) ellipse (1cm and 0.5cm) (0,0) node[uStyle] {} (-1,0) node[uStyle] {} (1,0) node[uStyle] {} (1.3,-2) node {$I$} (1.3,-4) node {$I^+$} (0,1.7) node {$C$} (0,0.4) node {$c_i$} (0,-2) node[uStyle] {} (-0.4,-2) node {$w$} (0,-4) node[uStyle] {} (-0.4,-4) node {$v$} (0,-5) node[uStyle] {} (-0.4,-5) node {$u$};
\end{tikzpicture}
\caption{}
\end{subfigure}%
\begin{subfigure}{0.25\textwidth}
\centering
\begin{tikzpicture}[decoration={markings, mark=at position 0.5 with {\arrow{>}}}, scale=0.8, every node/.style={scale=0.8}]
\draw[thick] (0,0) edge[postaction={decorate}] (1,0) (-1,0) edge[postaction={decorate}] (0,0) (1,0) edge[dash pattern=on 1pt off 2pt on 1pt off 2pt on 1pt off 2pt on 1pt off 2pt on 80pt off 2pt on 1pt off 2pt on 1pt off 2pt on 1pt off 2pt, postaction={decorate}, out=45, in=135, looseness=3] (-1,0) (0,0) edge[postaction={decorate}] (0.8,-2) (-0.8,-2) edge[postaction={decorate}] (0, 0) (0.8,-2) edge[postaction={decorate}] (0.8,-4) (-0.8,-4) edge[postaction={decorate}] (-0.8,-2) (0.8,-5) edge[postaction={decorate}] (0.8,-4) (-0.8,-4) edge[postaction={decorate}] (-0.8,-5);
\draw[thick] (-0.8,-2) ellipse (1cm and 0.5cm) (0.8,-2) ellipse (1cm and 0.5cm) (0.8,-4) ellipse (1cm and 0.5cm) (-0.8,-4) ellipse (1cm and 0.5cm) (0,0) node[uStyle] {} (-1,0) node[uStyle] {} (1,0) node[uStyle] {} (0.8,-2) node[uStyle] {} (-0.8,-2) node[uStyle] {} (0.8,-4) node[uStyle] {} (-0.8,-4) node[uStyle] {} (0.8,-5) node[uStyle] {} (-0.8,-5) node[uStyle] {} (2.1,-2) node {$O$} (-2.1,-2) node {$I$} (2.2,-4) node {$N^+_O$} (-2.2,-4) node {$N^-_I$} (0,1.7) node {$C$} (0,0.4) node {$c_i$} (-1.2,-2) node {$w_1$} (-1.2,-4) node {$v_1$} (-1.2,-5) node {$u_1$} (1.2,-2) node {$w_2$} (1.2,-4) node {$v_2$} (1.2,-5) node {$u_2$};
\end{tikzpicture}
\caption{}
\end{subfigure}
\caption{The dipolarity argument of Cases (a-d) in Claim~\ref{S-claim-P5-dipolar}.}
\label{fig-S-def-P5}
\end{figure}

\begin{claim}
\label{S-claim-P5-dipolar}
For each case in Definition~\ref{S-def-P5}, it holds that $S$ is a dipolar set of $D$.  
\end{claim}

\begin{proof}[Proof of Claim~\ref{S-claim-P5-dipolar}]

\textbf{Case (a)}. Note that $C$ and $I$ are 0-in-safe in $S$. Moreover, $N^-_I$ is 0-in-safe in $N[C]$. To see this, suppose there exists $v\in N^-_I$ such that $u\in N^-(v)\setminus N[C]$. Let $v\to w$ with $w\in I$, and $w\to c_i$ with $c_i\in C$ for some $i\in \mathbb{N}$; see Figure~\ref{fig-S-def-P5}(a). Note that $uc_i$, $uc_{i+1}$, $uc_{i-1}$, $vc_{i+1}$, and $vc_{i-1}$ do not exist since $u,v\not\in N[C]$. Since $D$ is $K_3$-free, $uw$, $vc_i$, $wc_{i+1}$, and $wc_{i-1}$ do not exist. Now $u\to v\to w\to c_i\to c_{i+1}$ forms an induced $P_5^+(>>)$ and $u\to v\to w\to c_i\from c_{i-1}$ forms an induced $P_5^+(><)$, a contradiction. 

Observe that $O\setminus IO$ is 0-out-safe in $N[C]$ when $\mathcal{H}=\{P_5^+(>>)\}$ and 0-in-safe in $N[C]$ when $\mathcal{H}=\{P_5^+(><)\}$. To see this, suppose first that $\mathcal{H}=\{P_5^+(>>)\}$ and there exists $b\in O\setminus IO$ such that $a_1\in N^+(b)\setminus N[C]$. By Lemma~\ref{p4-lem}, there exists $j$ such that $c_{j-2}\to c_{j-1}\to c_j\to b$ is induced; see Figure~\ref{fig-S-def-P5}(a). Note that $a_1c_{j-1}$ and $a_1c_{j-2}$ do not exist since $a_1\not\in N[C]$ and $a_1c_j$ does not exist since $D$ is $K_3$-free. Now $c_{j-2}\to c_{j-1}\to c_j\to b\to a_1$ forms an induced $P_5^+(>>)$, a contradiction. 

A similar argument works when $\mathcal{H}=\{P_5^+(><)\}$ and there exists $b\in O\setminus IO$ such that $a_2\in N^-(b)\setminus N[C]$; see Figure~\ref{fig-S-def-P5}(a). Thus, $S$ is a dipolar set of $D$.

\textbf{Case (b).} Note that $C$ and $O$ are 0-in-safe in $S$. Moreover, $N^-_O$ is 0-in-safe in $N[C]$. To see this, suppose there exists $v\in N^-_O$ such that $u\in N^-(v)\setminus N[C]$. Let $v\to w$ with $w\in O$, and $c_i\to w$ with $c_i\in C$ for some $i\in \mathbb{N}$; see Figure~\ref{fig-S-def-P5}(b). Note that $uc_i$, $uc_{i+1}$, $uc_{i-1}$, $vc_{i+1}$, and $vc_{i-1}$ do not exist since $u,v\not\in N[C]$. Since $D$ is $K_3$-free, $uw$, $vc_i$, $wc_{i+1}$, and $wc_{i-1}$ do not exist. Now $u\to v\to w\from c_i\to c_{i+1}$ forms an induced $P_5^+(<>)$ and $u\to v\to w\from c_i\from c_{i-1}$ forms an induced $P_5^+(<<)$, a contradiction. 

Observe that $I\setminus IO$ is 0-out-safe in $N[C]$ when $\mathcal{H}=\{P_5^+(<>)\}$ and 0-in-safe in $N[C]$ when $\mathcal{H}=\{P_5^+(<<)\}$. To see this, suppose first that $\mathcal{H}=\{P_5^+(<>)\}$ and there exists $b\in I\setminus IO$ such that $a_1\in N^+(b)\setminus N[C]$. By Lemma~\ref{p4-lem}, there exists $j$ such that $c_{j-2}\to c_{j-1}\to c_j\from b$ is induced; see Figure~\ref{fig-S-def-P5}(b). Note that $a_1c_{j-1}$ and $a_1c_{j-2}$ do not exist since $a_1\not\in N[C]$ and $a_1c_j$ does not exist since $D$ is $K_3$-free. Now $c_{j-2}\to c_{j-1}\to c_j\from b\to a_1$ forms an induced $P_5^+(<>)$, a contradiction. 

A similar argument works when $\mathcal{H}=\{P_5^+(<<)\}$ and there exists $b\in I\setminus IO$ such that $a_2\in N^-(b)\setminus N[C]$; see Figure~\ref{fig-S-def-P5}. Thus, $S$ is a dipolar set of $D$.

\textbf{Case (c).} Note that $C$ is 0-in-safe in $S$ and $I$ is 0-out-safe in $S$. Moreover, $I^+$ is 0-in-safe in $C\cup I$. To see this, suppose there exists $v\in I^+$ such that $u\in N^-(v)\setminus (C\cup I)$. Let $w\to v$ with $w\in I$, and $w\to c_i$ with $c_i\in C$ for some $i\in \mathbb{N}$; see Figure~\ref{fig-S-def-P5}(c). Note that $u\not\to c_i$, $u\not\to c_{i-1}$, and $v\not\to c_{i-1}$ since $u,v\not\in I$. Moreover, $c_i\not\to u$, $c_{i-1}\not\to u$, and $c_{i-1}\not\to v$; otherwise, $c_i\to u\to v\from w\to c_i$, $c_{i-1}\to u\to v\from w\to c_i\from c_{i-1}$ and $c_{i-1}\to v\from w\to c_i\from c_{i-1}$ form $J_5$, $J_2$, and $J_1$, respectively. Since $D$ is $K_3$-free, $uw$, $vc_i$, and $wc_{i-1}$ do not exist. Now $u\to v\from w\to c_i\from c_{i-1}$ forms an induced $P_5^-(><)$, a contradiction. Thus, $S$ is a dipolar set of $D$.

\textbf{Case (d).} Note that $C$ and $I\setminus IO$ are 0-in-safe in $S$ and $O$ is 0-out-safe in $S$. Moreover, $N^-_I$ is 0-out-safe in $N[C]$. To see this, suppose there exists $v_1\in N^-_I$ such that $u_1\in N^+(v_1)\setminus N[C]$. Let $v_1\to w_1$ with $w_1\in I$, and $w_1\to c_i$ with $c_i\in C$ for some $i\in \mathbb{N}$; see Figure~\ref{fig-S-def-P5}(d). Note that $u_1c_i$, $u_1c_{i-1}$, and $v_1c_{i-1}$ do not exist since $u_1,v_1\not\in N[C]$. Since $D$ is $K_3$-free, $u_1w_1$, $v_1c_i$, and $w_1c_{i-1}$ do not exist. Now $u_1\from v_1\to w_1\to c_i\from c_{i-1}$ forms an induced $P_5^-(<>)$, a contradiction. Similarly, $N_O^+$ is 0-in-safe in $N[C]$; otherwise, we can form $P_5^-(<>)$ through $u_2\to v_2\from w_2\from c_i\to c_{i+1}$; see Figure~\ref{fig-S-def-P5}(d).
\end{proof}

\begin{claim}
\label{S-claim-P5-color}
In Definition~\ref{S-def-P5}, it holds that $\dchi(D[S])\le 23$ for Cases (a) and (b), $\dchi(D[S])\le 6$ for Case (c), and $\dchi(D[S])\le 21$ for Case (d).
\end{claim}
 
\begin{proof}[Proof of Claim~\ref{S-claim-P5-color}]

Recall that $C$ is a shortest odd directed cycle of $D$, so $\dchi(D[C\setminus\{c_1\}])\le2$, by Lemma~\ref{odd-cycle-lem}. Thus, $\dchi(D[C])\le3$ for every case. 

Since $N_I^-$, $N_O^-$, and $N_O^+$ are either 0-in-safe or 0-out-safe in $N[C]$ in their respective cases, each set is independent. Similarly, since $I^+$ is 0-in-safe in $C\cup I$ in Case (c), it is independent. Thus, each of the above sets is 1-dicolorable. It remains to show that we can dicolor $I$ and $O$ in their respective cases. 

For Cases (a) and (b), let $N^-_{c_1,c_2}=N^-_I(\{c_1,c_2\})\setminus IO$ and $I'=I\setminus (IO\cup N^-_{c_1,c_2})$. Define $N^+_{c_1,c_2}$ and $O'$ analogously. Recall that $\dchi(D[IO])\le12$, by Lemma~\ref{IO-color}. Since $D$ is $K_3$-free, $N(c_i)$ is independent for every $i\in[2]$. So, $\dchi(D[N^-_{c_1,c_2}])\le2$ and $\dchi(D[N^+_{c_1,c_2}])\le2$. Now we dicolor $I'$ and $O'$.

\begin{figure}[h!]
\centering
\begin{tikzpicture}[decoration={markings, mark=at position 0.5 with {\arrow{>}}}, scale=0.8, every node/.style={scale=0.8}]
\draw[thick] (0,0) edge[postaction={decorate}] (1,0) (1,0) edge[dotted] (2,0) (2,0) edge[postaction={decorate}] (3,0) (3,0) edge[dotted] (6,0) (6,0) edge[postaction={decorate}] (7,0) (7,0) edge[dotted] (8,0) (8,0) edge[postaction={decorate}] (9,0) (9,0) edge[dash pattern=on 1pt off 2pt on 1pt off 2pt on 1pt off 2pt on 1pt off 2pt on 240pt off 2pt on 1pt off 2pt on 1pt off 2pt on 1pt off 2pt, postaction={decorate}, out=45, in=135] (0,0) (0,-2) edge[postaction={decorate}] (1,-2) (1,-2) edge[dotted] (2,-2) (2,-2) edge[postaction={decorate}] (3,-2) (3,-2) edge[dash pattern=on 1pt off 2pt on 1pt off 2pt on 1pt off 2pt on 1pt off 2pt on 85pt off 2pt on 1pt off 2pt on 1pt off 2pt on 1pt off 2pt, postaction={decorate}, out=-45, in=-135, looseness=1.7] (0,-2) (6,-2) edge[postaction={decorate}] (7,-2) (7,-2) edge[dotted] (8,-2) (8,-2) edge[postaction={decorate}] (9,-2) (9,-2) edge[dash pattern=on 1pt off 2pt on 1pt off 2pt on 1pt off 2pt on 1pt off 2pt on 85pt off 2pt on 1pt off 2pt on 1pt off 2pt on 1pt off 2pt, postaction={decorate}, out=-45, in=-135, looseness=1.7] (6,-2) (2,-2) edge[postaction={decorate}] (2,0) (8,0) edge[postaction={decorate}] (8,-2) (1,-2) edge[postaction={decorate}] (1,0) (7,0) edge[postaction={decorate}] (7,-2);
\draw[thick] (1.5,-2.5) ellipse (4cm and 1.2cm) (7.5,-2.5) ellipse (4cm and 1.2cm) (-0.7,-1.5) -- (-0.7,-3.5) (9.7,-1.5) -- (9.7,-3.5) (4.5,-2.5) node {$IO$} (-1.5,-2.5) node {$N^-_{c_1,c_2}$} (10.5,-2.5) node {$N^+_{c_1,c_2}$} (-3,-2.5) node {$I$} (12,-2.5) node {$O$} (1.55,-4.3) node {$I'$} (7.5,-4.3) node {$O'$} (4.5,1) node {$C$} (1.55,-2.5) node {$C_I$} (7.5,-2.5) node {$C_O$} (1,0.4) node {$c_i$} (2,0.4) node {$c_j$} (7,0.4) node {$c_x$} (8,0.4) node {$c_y$} (0.7,-1.7) node {$r_k$} (2.3,-1.7) node {$r_l$} (6.7,-1.7) node {$r_z$} (8.3,-1.7) node {$r_w$};
\draw[thick, decorate, decoration={calligraphic brace, mirror, amplitude=3mm}] (-0.7,-3.7) -- (3.8,-3.7);
\draw[thick, decorate, decoration={calligraphic brace, mirror, amplitude=3mm}] (5.3,-3.7) -- (9.7,-3.7);
\foreach \i in {0,1,2,3,6,7,8,9}
\draw[thick] (\i,0) node[uStyle] {} (\i,-2) node[uStyle] {};
\end{tikzpicture}
\caption{The dicoloring argument for Cases (a-b) in Claim~\ref{S-claim-P5-color}.}
\label{fig-S-def-P5-color-ab}
\end{figure}
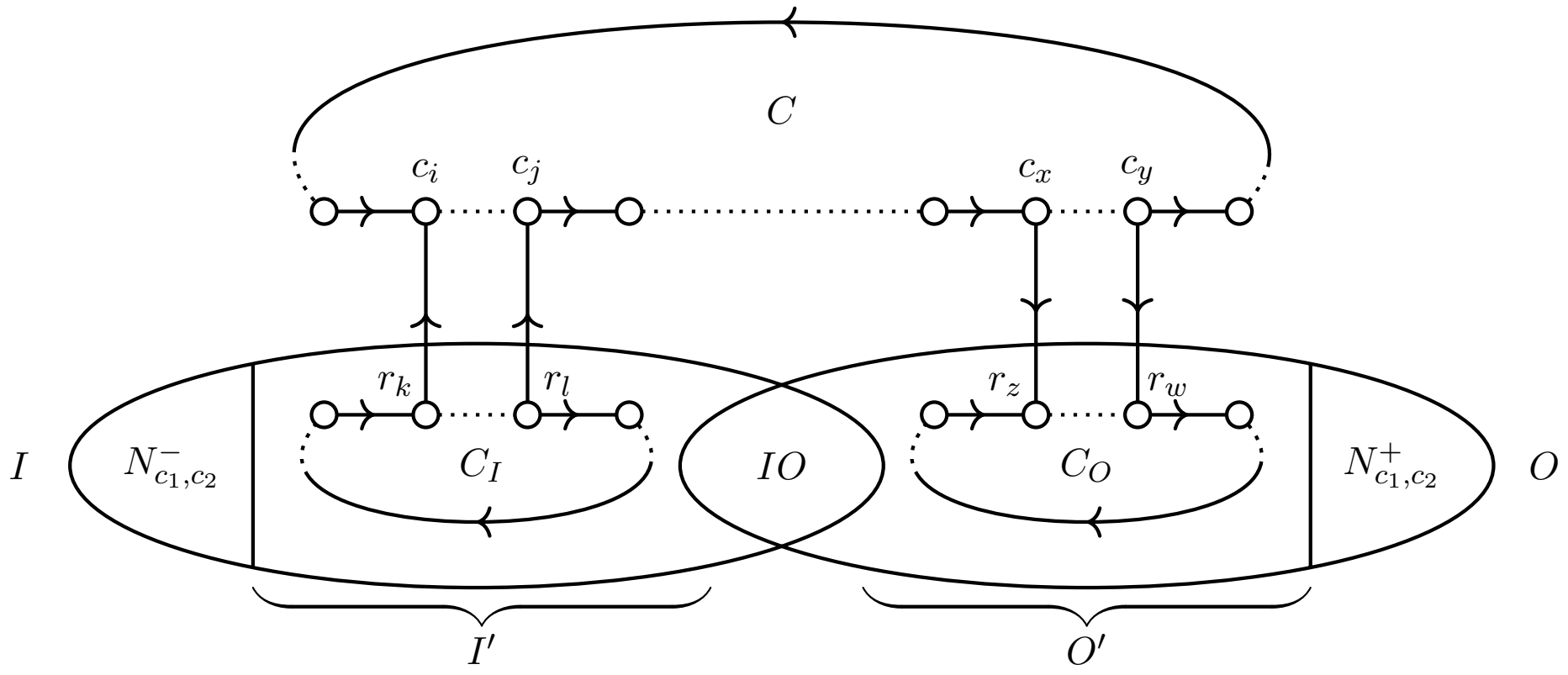

\textbf{Case (a).} Observe that $I'$ contains no odd directed cycle $C_I$. To see this, suppose $C_I$ exists with vertices $r_1,r_2,\dots,r_q$ in cyclic order. Let $i$ (resp. $j$) be the smallest (resp. largest) index such that $c_i$ (resp. $c_j$) has a neighbor on $C_I$. By Lemma~\ref{p4-lem}, there exists $k$ (resp. $l$) such that $r_{k-2}\to r_{k-1}\to r_k\to c_i$ (resp. $r_{l-2}\to r_{l-1}\to r_l\to c_j$) is induced; see Figure~\ref{fig-S-def-P5-color-ab}. Since $D$ is $K_3$-free, $c_{i-1}r_k$ and $c_{j+1}r_l$ do not exist. Moreover, $r_{k-1}c_{i-1}$, $r_{k-2}c_{i-1}$, $r_{l-1}c_{j+1}$, and $r_{l-2}c_{j+1}$ do not exist, by the choice of $i$ and $j$ (recall that $I'$ contains no neighbors of $c_1$ or $c_2$, so $c_{i-1}=2$, $c_{i-2}=1$ and $c_{j+1}=1$, $c_{j+2}=2$ at worst). Now $r_{k-2}\to r_{k-1}\to r_k\to c_i\from c_{i-1}$ and $r_{l-2}\to r_{l-1}\to r_l\to c_j\to c_{j+1}$ form $P_5^+(><)$ and $P_5^+(>>)$, respectively, a contradiction. Thus, $\dchi(D[I'])\le2$, by Lemma~\ref{odd-cycle-lem}.

Observe that $O'$ contains no directed cycle $C_O$. To see this, suppose $C_O$ exists with vertices $r_1,r_2,\dots,r_q$ in cyclic order. Let $x$ be the smallest index such that $c_x$ has a neighbor, say $r_z$, on $C_O$; see Figure~\ref{fig-S-def-P5-color-ab}. Since $D$ is $K_3$-free, $c_{x-2}c_x$, $c_{x-1}r_z$, $c_xr_{z-1}$, and $c_xr_{z+1}$ do not exist. Moreover, $c_{x-2}r_z$, $c_{x-1}r_{z-1}$, $c_{x-2}r_{z-1}$, $c_{x-1}r_{z+1}$ and $c_{x-2}r_{z+1}$ do not exist, by the choice of $x$. Now $c_{x-2}\to c_{x-1}\to c_x\to r_z\from r_{z-1}$ and $c_{x-2}\to c_{x-1}\to c_x\to r_z\to r_{z+1}$ form $P_5^+(><)$ and $P_5^+(>>)$, respectively, a contradiction. Thus, $\dchi(D[O'])\le1$. 

Now $\dchi(D[S])\le \dchi(D[C])+\dchi(D[N^-_I])+\dchi(D[IO])+\dchi(D[N^-_{c_1,c_2}])+\dchi(D[N^+_{c_1,c_2}])+\dchi(D[I'])+\dchi(D[O'])\le 3+1+12+2+2+2+1=23$.

\textbf{Case (b).} Observe that $O'$ contains no odd directed cycle $C_O$. To see this, suppose $C_O$ exists with vertices $r_1,r_2,\dots,r_q$ in cyclic order. Let $x$ (resp. $y$) be the smallest (resp. largest) index such that $c_x$ (resp. $c_y$) has a neighbor on $C_O$. By Lemma~\ref{p4-lem}, there exists $z$ (resp. $w$) such that $r_{z-2}\to r_{z-1}\to r_z\from c_x$ (resp. $r_{w-2}\to r_{w-1}\to r_w\from c_y$) is induced; see Figure~\ref{fig-S-def-P5-color-ab}. Since $D$ is $K_3$-free, $c_{x-1}r_z$ and $c_{y+1}r_w$ do not exist. Moreover, $r_{z-1}c_{x-1}$, $r_{z-2}c_{x-1}$, $r_{w-1}c_{y+1}$, and $r_{w-2}c_{y+1}$ do not exist, by the choice of $x$ and $y$. Now $r_{z-2}\to r_{z-1}\to r_z\from c_x\from c_{x-1}$ and $r_{w-2}\to r_{w-1}\to r_w\from c_y\to c_{y+1}$ form $P_5^+(<<)$ and $P_5^+(<>)$, respectively, a contradiction. Thus, $\dchi(D[O'])\le2$, by Lemma~\ref{odd-cycle-lem}.

Observe that $I'$ contains no directed cycle $C_I$. To see this, suppose $C_I$ exists with vertices $r_1,r_2,\dots,r_q$ in cyclic order. Let $i$ be the smallest index such that $c_i$ has a neighbor, say $r_k$, on $C_I$; see Figure~\ref{fig-S-def-P5-color-ab}. Since $D$ is $K_3$-free, $c_{i-2}c_i$, $c_{i-1}r_k$, $c_ir_{k-1}$, and $c_ir_{k+1}$ do not exist. Moreover, $c_{i-2}r_k$, $c_{i-1}r_{k-1}$, $c_{i-2}r_{k-1}$, $c_{i-1}r_{k+1}$ and $c_{i-2}r_{k+1}$ do not exist, by the choice of $i$. Now $c_{i-2}\to c_{i-1}\to c_i\from r_k\from r_{k-1}$ and $c_{i-2}\to c_{i-1}\to c_i\from r_k\to r_{k+1}$ form $P_5^+(<<)$ and $P_5^+(<>)$, respectively, a contradiction. Thus, $\dchi(D[I'])\le1$. 

Now $\dchi(D[S])\le 3+1+12+2+2+2+1=23$.

\begin{figure}[h!]
\centering
\hspace*{-1cm}\begin{subfigure}{0.28\textwidth}
\centering
\begin{tikzpicture}[decoration={markings, mark=at position 0.5 with {\arrow{>}}}, scale=0.8, every node/.style={scale=0.8}]
\draw[thick] (0,0) edge[postaction={decorate}] (1,0) (1,0) edge[dash pattern=on 1pt off 2pt on 1pt off 2pt on 1pt off 2pt on 1pt off 2pt on 65pt off 2pt on 1pt off 2pt on 1pt off 2pt on 1pt off 2pt, postaction={decorate}, out=45, in=135, looseness=6] (0,0) (1,-2) edge[postaction={decorate}] (2,-2) (3,-2) edge[postaction={decorate}] (2,-2) (1,-2) edge[postaction={decorate}] (1,0);
\draw[thick] (2,-2.1) ellipse (1.5cm and 0.5cm) (0,0) node[uStyle] {} (1,0) node[uStyle] {} (1,-2) node[uStyle] {} (2,-2) node[uStyle] {} (3,-2) node[uStyle] {} (0.5,0.7) node {$C$} (0.2,-2.1) node {$I$} (1.3,-0.2) node {$c_i$} (1,-2.3) node {$x$} (2,-2.3) node {$y$} (3,-2.3) node {$z$} (1.5,-3.5) node {(c)};
\end{tikzpicture}
\end{subfigure}
\hfill
\begin{subfigure}{0.68\textwidth}
\centering
\begin{tikzpicture}[decoration={markings, mark=at position 0.5 with {\arrow{>}}}, scale=0.8, every node/.style={scale=0.8}]
\begin{scope}
\draw[thick] (0,0) edge[postaction={decorate}] (2,0) (2,0) edge[postaction={decorate}] (4,0) (0,2) edge[postaction={decorate}] (1,2) (1,2) edge[dotted] (2,2) (2,2) edge[postaction={decorate}] (3,2) (3,2) edge[dotted] (4,2) (4,2) edge[dash pattern=on 1pt off 2pt on 1pt off 2pt on 1pt off 2pt on 1pt off 2pt on 115pt off 2pt on 1pt off 2pt on 1pt off 2pt on 1pt off 2pt, postaction={decorate}, out=45, in=135, looseness=1.5] (0,2) (0,2) edge[postaction={decorate}] (0,0) (2,2) edge[postaction={decorate}] (2,0) (4,2) edge[postaction={decorate}] (4,0);
\draw[thick] (2,-0.1) ellipse (2.7cm and 0.5cm) (0,0) node[uStyle] {} (2,0) node[uStyle] {} (4,0) node[uStyle] {} (0,2) node[uStyle] {} (1,2) node[uStyle] {} (2,2) node[uStyle] {} (3,2) node[uStyle] {} (4,2) node[uStyle] {} (0,-0.3) node {$u$} (2,-0.3) node {$v$} (4,-0.3) node {$w$} (-0.6,2) node {$c_{f(u)}$} (1,1.6) node {$c_{f(u)+1}$} (2,2.3) node {$c_{f(v)}$} (3,1.6) node {$c_{f(v)+1}$} (4.6,2) node {$c_{f(w)}$} (-1,-0.1) node {$O$} (2,2.9) node {$C$} (5.5,-1.5) node {(d)};
\end{scope}
\begin{scope}[xshift=7cm]
\draw[thick] (0,0) edge[postaction={decorate}] (2,0) (2,0) edge[postaction={decorate}] (4,0) (0,2) edge[dotted] (1,2) (1,2) edge[postaction={decorate}] (2,2) (2,2) edge[dotted] (3,2) (3,2) edge[postaction={decorate}] (4,2) (4,2) edge[dash pattern=on 1pt off 2pt on 1pt off 2pt on 1pt off 2pt on 1pt off 2pt on 115pt off 2pt on 1pt off 2pt on 1pt off 2pt on 1pt off 2pt, postaction={decorate}, out=45, in=135, looseness=1.5] (0,2) (0,0) edge[postaction={decorate}] (0,2) (2,0) edge[postaction={decorate}] (2,2) (4,0) edge[postaction={decorate}] (4,2);
\draw[thick] (2,-0.1) ellipse (2.7cm and 0.5cm) (0,0) node[uStyle] {} (2,0) node[uStyle] {} (4,0) node[uStyle] {} (0,2) node[uStyle] {} (1,2) node[uStyle] {} (2,2) node[uStyle] {} (3,2) node[uStyle] {} (4,2) node[uStyle] {} (0,-0.3) node {$u$} (2,-0.3) node {$v$} (4,-0.3) node {$w$} (-0.6,2) node {$c_{l(u)}$} (1,1.6) node {$c_{l(v)-1}$} (2,2.4) node {$c_{l(v)}$} (3,1.6) node {$c_{l(w)-1}$} (4.6,2) node {$c_{l(w)}$} (5.3,-0.1) node {$I\setminus IO$} (2,2.9) node {$C$} (0,-1.5) node {\textcolor{white}{blank}};
\end{scope}
\end{tikzpicture}
\end{subfigure}
\caption{The dicoloring argument of Cases (c-d) in Claim~\ref{S-claim-P5-dipolar}.}
\label{fig-S-def-P5-color-cd}
\end{figure}
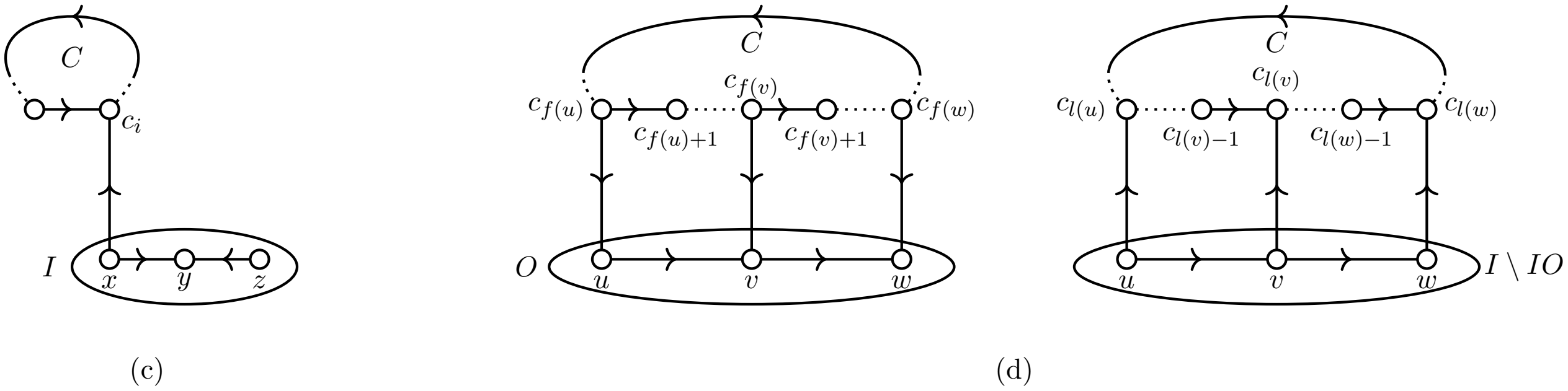

\textbf{Case (c).} Observe that $I$ contains no vertex $y$ with at least two in-neighbors $x$ and $z$ in $I$. To see this, suppose such $x$, $y$, and $z$ exist in $I$. Let $i$ be an index such that $x\to c_i$; see Figure~\ref{fig-S-def-P5-color-cd}(c). Since $D$ is $K_3$-free, $c_{i-1}x$, $c_iy$, and $xz$ do not exist. Moreover, $c_{i-1}\not\to y$ and $z\not\to c_i$; otherwise $c_{i-1}\to y\from x\to c_i\from c_{i-1}$ and $z\to c_i\from x\to y\from z$, respectively, form $J_1$. Similarly, $y\not\to c_{i-1}$ and $c_i\not\to z$; otherwise $y\to c_{i-1}\to c_i\from x\to y$ and $c_i\to z\to y\from z\to c_i$, respectively, form $J_5$. Further, $c_{i-1}\not\to z$ and $z\not\to c_{i-1}$; otherwise, $c_{i-1}\to z\to y\from x\to c_i\from c_{i-1}$ and $z\to c_{i-1}\to c_i\from x\to y\from z$, respectively, form $J_2$. So, $c_{i-1}\to c_i\from x\to y\from z$ forms $P_5^-(><)$, a contradiction. Thus, $\dchi(D[I])\le 2$, by Observation~\ref{obs-max-deg}. 

Now $\dchi(D[S])\le 3+1+2=6$.

\medskip
For Case (d), for every $v\in O$ (resp. $v\in I\setminus IO$), denote by $f(v)$ (resp. $l(v)$) the smallest (resp. largest) index such that $c_{f(v)}$ (resp. $c_{l(v)}$) is an in-neighbor (resp. out-neighbor) of $v$ on $C$. For each $i\in[4]$, let $S^i_O=\{v\in O: f(v)\equiv i \text{ mod } 4\}$ and let $S^i_I=\{v\in I\setminus IO: l(v)\equiv i \text{ mod } 4\}$. Let $\sigma^i_O$ and $\sigma^i_I$ be an ordering of $S^i_O$ and $S^i_I$ by decreasing value of $f$ and $l$, respectively (breaking ties arbitrarily). 

\textbf{Case (d).} Fix $i\in [4]$. Observe that $\sigma_O^i$ does not contain a backward directed path of length 2. To see this, suppose there exist $u,v,w\in S^i_O$ such that $u\to v\to w$ and $f(u)\le f(v)\le f(w)$; see Figure~\ref{fig-S-def-P5-color-cd}(d left). Since $D$ is $K_3$-free, $f(u)\neq f(v)$ and $f(v)\neq f(w)$, which implies $f(u)\neq f(w)$.  Forbidding $K_3$ also means $uc_{f(u)+1}$, $vc_{f(u)}$, $uc_{f(v)}$, $vc_{f(v)+1}$, $wc_{f(v)}$, and $vc_{f(w)}$ do not exist. By the definitions of $f(v)$ and $f(w)$, respectively, $c_{f(u)+1}\not\to v$ and $c_{f(v)+1}\not\to w$. Moreover, $v\not\to c_{f(u)+1}$ and $w\not\to c_{f(v)+1}$; otherwise, $v\to c_{f(u)+1}\tos c_{f(v)}\to v$ and $w\to c_{f(v)+1}\tos c_{f(w)}\to w$, respectively, form odd directed cycles shorter than $C$. Since $D$ is $J_2$-free, $c_{f(v)}\not\to c_{f(u)+1}$ and $c_{f(w)}\not\to c_{f(v)+1}$. Further, $c_{f(u)+1}\not\to c_{f(v)}$ and $c_{f(v)+1}\not\to c_{f(w)}$; otherwise, $c_{f(u)+1}\to c_{f(v)}\to c_{f(v)+1}\tos c_{f(w)}\tos c_{f(u)}\to c_{f(u)+1}$ and $c_{f(v)+1}\to c_{f(w)}\tos c_{f(u)}\to c_{f(u)+1}\tos c_{f(v)}\to c_{f(v)+1}$, respectively, form directed odd cycles shorter than $C$. Similarly, $c_{f(v)}\not\to c_{f(u)}$ and $c_{f(w)}\not\to c_{f(v)}$; otherwise, $c_{f(v)}\to c_{f(u)}\to c_{f(u)+1}\tos c_{f(v)}$ and $c_{f(w)}\to c_{f(v)}\to c_{f(v)+1}\tos c_{f(w)}$, respectively, form directed odd cycles shorter than $C$. If $c_{f(u)}\to c_{f(v)}$ and $c_{f(v)}\to c_{f(w)}$, then $c_{f(u)}\to c_{f(v)}\to c_{f(w)}\tos c_{f(u)}$ forms an odd directed cycle shorter than $C$. So, we may assume $c_{f(u)}\not\to c_{f(v)}$, by symmetry. Now $c_{f(u)+1}\from c_{f(u)}\to u\to v\from c_{f(v)}$ forms $P_5^-(<>)$, a contradiction. Thus, $\dchi(D[S^i_O])\le2$, by Lemma~\ref{backward-path-lem}. 

Using similar arguments on $l$ and $I\setminus IO$, we can show $\dchi(D[S^i_I])\le2$ for every $i\in [4]$; see Figure~\ref{fig-S-def-P5-color-cd}(d right).

Now $\dchi(D[S])\le 3+1+1+8+8=21$.
\end{proof}

Since each color is used on a 0-in-safe set or a 0-out-safe set, we are done by Lemma~\ref{dipolar-lem}.

\end{proof}

\section{Forbidding Orientations of $Y$}\label{sec3}

We first show that certain configurations in $D$ for different cases of the Main $Y$ Lemma provide dipolar sets that are easy to dicolor. 

Let $J_4$ be a digraph with vertices $x_1,x_2,x_3,x_4$ and arcs forming $x_1\to x_2\to x_3\from x_4\from x_1$; see Level 1 in Figure~\ref{fig-J4}.

\begin{lem}
\label{lem-J4}
If $\mathcal{H}=\{Y^+(>>),J_5\}$ and $D$ contains $J_4$ as a subgraph, then $\dchi(D)\le7$. 
\end{lem}

\begin{proof}
We will often use $J_4$ to denote $V(J_4)$. Let $S_3=N^-(x_3)\setminus J_4$ and let $N_3=N^-(S_3)\setminus (J_4\cup S_3)$. Now let $S=J_4\cup S_3\cup N_3$. 

\begin{figure}[h!]
\centering
\begin{tikzpicture}[decoration={markings, mark=at position 0.5 with {\arrow{>}}}, scale=0.8, every node/.style={scale=0.8}]
\draw[thick] (2,0) edge[postaction={decorate}] (5,0) (5,0) edge[postaction={decorate}] (8,0) (11,0) edge[postaction={decorate}] (8,0) (2,0) edge[postaction={decorate}, out=135, in=45, looseness=0.7] (11,0) (8,-1.5) edge[postaction={decorate}] (8,0) (8,-3.5) edge[postaction={decorate}] (8,-1.5) (8,-3.5) edge[postaction={decorate}] (7.5,-5) (8,-3.5) edge[postaction={decorate}] (8.5,-5);
\draw[thick] (8,-1.5) circle (0.5cm) (8,-3.5) circle (0.5cm);
\draw[thick] (2,0) node[uStyle] {} (5,0) node[uStyle] {} (8,0) node[uStyle] {} (11,0) node[uStyle] {} (8,-1.5) node[uStyle] {} (8,-3.5) node[uStyle] {} (7.5,-5) node[uStyle] {} (8.5,-5) node[uStyle] {} (7.7,-1.5) node {$a$} (7.7,-3.5) node {$b$} (7.5,-5.3) node {$u_1$} (8.5,-5.3) node {$u_2$} (8.8,-1.5) node {$S_3$}(8.8,-3.5) node {$N_3$} (2.1,0.3) node {$x_1$} (5,0.3) node {$x_2$} (8,0.3) node {$x_3$} (10.9,0.3) node {$x_4$} (-0.5,0) node {Level 1} (-0.5,-1.5) node {Level 2} (-0.5,-3.5) node {Level 3}; 
\end{tikzpicture} 
\caption{Level 1 shows the digraph $J_4$. The dipolar set $S$ in Lemma~\ref{lem-J4} is the union of the vertices in all three levels.}
\label{fig-J4}
\end{figure}
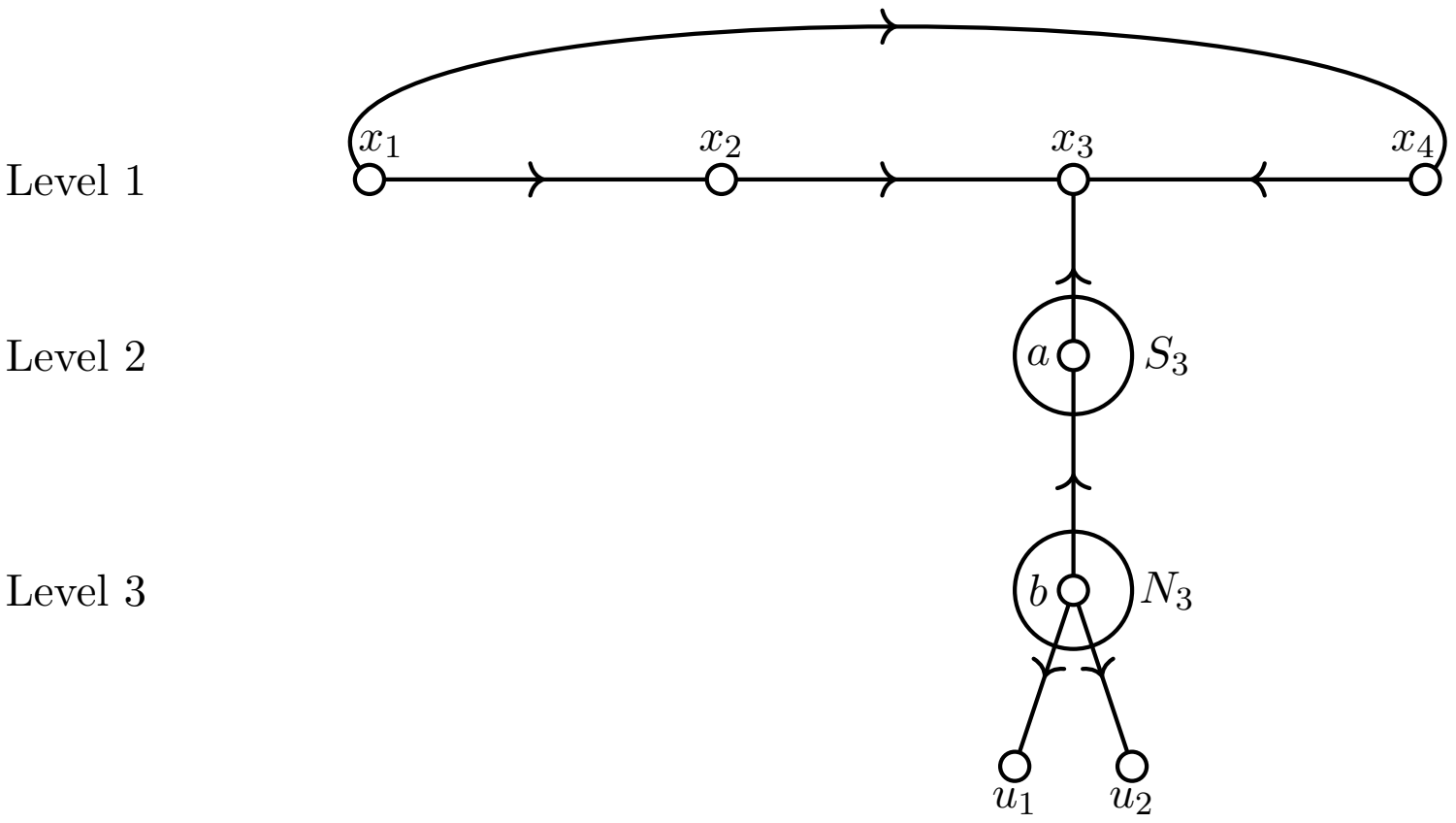

\begin{claim}
\label{claim-J4-dipolar}
$S$ is a semi-dipolar set of $D$.
\end{claim}

\begin{proof}[Proof of Claim~\ref{claim-J4-dipolar}] 
Observe that $S_3\cup\{x_3\}$ is 0-in-safe in $S$. Moreover, $\{x_1,x_2,x_4\}$ is bad in $S$. Recall that $J_5$ cannot appear as a subgraph in $D$ since it is implicitly induced by forbidding $K_3$.

It suffices to show that $N_3$ is 1-out-safe in $J_4\cup S_3$. To see this, suppose there exists $b\in N_3$ with $u_1,u_2\in N^+(b)\setminus(J_4\cup S_3)$. Let $b\to a$ with $a\in S_3$; see Figure~\ref{fig-J4}. Observe that $u_1\not\to x_3$ and $u_2\not\to x_3$ since $u_1,u_2\not\in S_3$. Moreover, $x_3\not\to u_1$ and $x_3\not\to u_2$; otherwise, $x_3\to u_1\from b\to a\to x_3$ and $x_3\to u_2\from b\to a\to x_3$, respectively, form $J_5$. Since $D$ is $K_3$-free, $u_1u_2$, $u_1a$, $u_2a$, and $bx_3$ do not exist. So, $D[\{x_3,a,b,u_1,u_2\}]$ forms an induced $Y^+(>>)$, a contradiction. 
\end{proof}

\begin{claim}
\label{claim-J4-color}
$\dchi(D[S_3\cup\{x_3\}])\le1$ and $\dchi_l(D[N_3])\le2$.
\end{claim}

\begin{proof}[Proof of Claim~\ref{claim-J4-color}]
Since $N_3$ is 1-out-safe in $J_4\cup S_3$, it does not contain a vertex $y$ with at least two out-neighbors in $N_3$ (otherwise, the same arguments above still work). So, $\dchi_l(D[N_3])\le2$, by Observation~\ref{obs-max-deg}. Since $D$ is $K_3$-free, $S_3$ is independent, so is 1-dicolorable. Clearly, $x_3$ can be colored with the same color used on $S_3$. Thus, $\dchi(D[S_3\cup\{x_3\}])\le1$.
\end{proof}

Since each color is used on an in-safe or out-safe set, $\dchi_l(D[N_3])\le2=3-1$, and the set of bad vertices satisfies $|\{x_1,x_2,x_4\}|=3$, we are done by Lemma~\ref{semi-dipolar-lem}.
\end{proof}

\begin{lem}
\label{lem-J1-b}
If $\mathcal{H}=\{Y^-(<>),J_5\}$ and $D$ contains $J_1$ as a subgraph, then $\dchi(D)\le8$. 
\end{lem}

\begin{proof}
We will often use $J_1$ to denote $V(J_1)$. Let $S_1=N^-(x_1)\setminus J_1$ and let $N_1=N^+(S_1)\setminus (J_1\cup S_1)$. Now let $S=J_1\cup S_1\cup N_1$. 

\begin{claim}
\label{claim-J1-b-dipolar}
$S$ is a semi-dipolar set of $D$.
\end{claim}

\begin{proof}[Proof of Claim~\ref{claim-J1-b-dipolar}] 
Observe that $\{x_1\}$ is 0-in-safe in $S$ and $S_1$ is 0-out-safe in $S$. Moreover, $\{x_2,x_3,x_4\}$ is bad in $S$. Recall that $J_5$ cannot appear as a subgraph in $D$ since it is implicitly induced by forbidding $K_3$.

It suffices to show that $N_1$ is 1-in-safe in $J_1\cup S_1$. To see this, suppose there exists $b\in N_1$ with $u_1,u_2\in N^-(b)\setminus(J_1\cup S_1)$. Let $a\to b$ with $a\in S_1$; see Figure~\ref{fig-J1}. Observe that $u_1\not\to x_1$ and $u_2\not\to x_1$ since $u_1,u_2\not\in S_1$. Moreover, $x_1\not\to u_1$ and $x_1\not\to u_2$; otherwise, $x_1\to u_1\to b\from a\to x_1$ and $x_1\to u_2\to b\from a\to x_1$, respectively, form $J_5$. Since $D$ is $K_3$-free, $u_1u_2$, $u_1a$, $u_2a$, and $bx_1$ do not exist. So, $D[\{x_1,a,b,u_1,u_2\}]$ forms an induced $Y^-(<>)$, a contradiction. 
\end{proof}

\begin{claim}
\label{claim-J1-b-color}
$\dchi(D[S_1\cup\{x_1\}])\le2$ and $\dchi_l(D[N_1])\le2$.
\end{claim}

\begin{proof}[Proof of Claim~\ref{claim-J1-b-color}]
Since $N_1$ is 1-in-safe in $J_1\cup S_1$, it does not contain a vertex $y$ with at least two in-neighbors in $N_1$ (otherwise, the same arguments above still work). So, $\dchi_l(D[N_1])\le2$, by Observation~\ref{obs-max-deg}. Since $D$ is $K_3$-free, $S_1$ is independent, so 1-dicolorable. Clearly, $x_1$ is 1-dicolorable. Thus, $\dchi(D[S_1\cup\{x_1\}])\le1+1=2$.
\end{proof}

Since each color is used on an in-safe or out-safe set, $\dchi_l(D[N_1])\le2=3-1$, and the set of bad vertices satisfies $|\{x_2,x_3,x_4\}|=3$, we are done by Lemma~\ref{semi-dipolar-lem}.
\end{proof}

\begin{lem}
\label{lem-J5}
If $\mathcal{H}=\{Y^+(<>),J_4\}$ and $D$ contains $J_5$ as a subgraph, then $\dchi(D)\le23$. 
\end{lem}

\begin{proof}
We will often use $J_5$ to denote $V(J_5)$. For each $i\in[4]$, let $S^+_i=N^+(x_i)\setminus(J_5\cup\bigcup_{j>i}N(x_j))$ and $S^-_i=N^-(x_i)\setminus(J_5\cup\bigcup_{j>i}N(x_j))$. Observe that $\bigcup_{i\in[4]}(S^+_i\cup S^-_i)=N(J_5)\setminus J_5$. For each $i\in[4]$, let $N^+_i=\{v\in N^+(S^-_i)\setminus N[J_5]\}$. Let $S=N[J_5]\cup N^+_1\cup N^+_2\cup N^+_3\cup N^+_4$; see Figure~\ref{fig-J5}. 

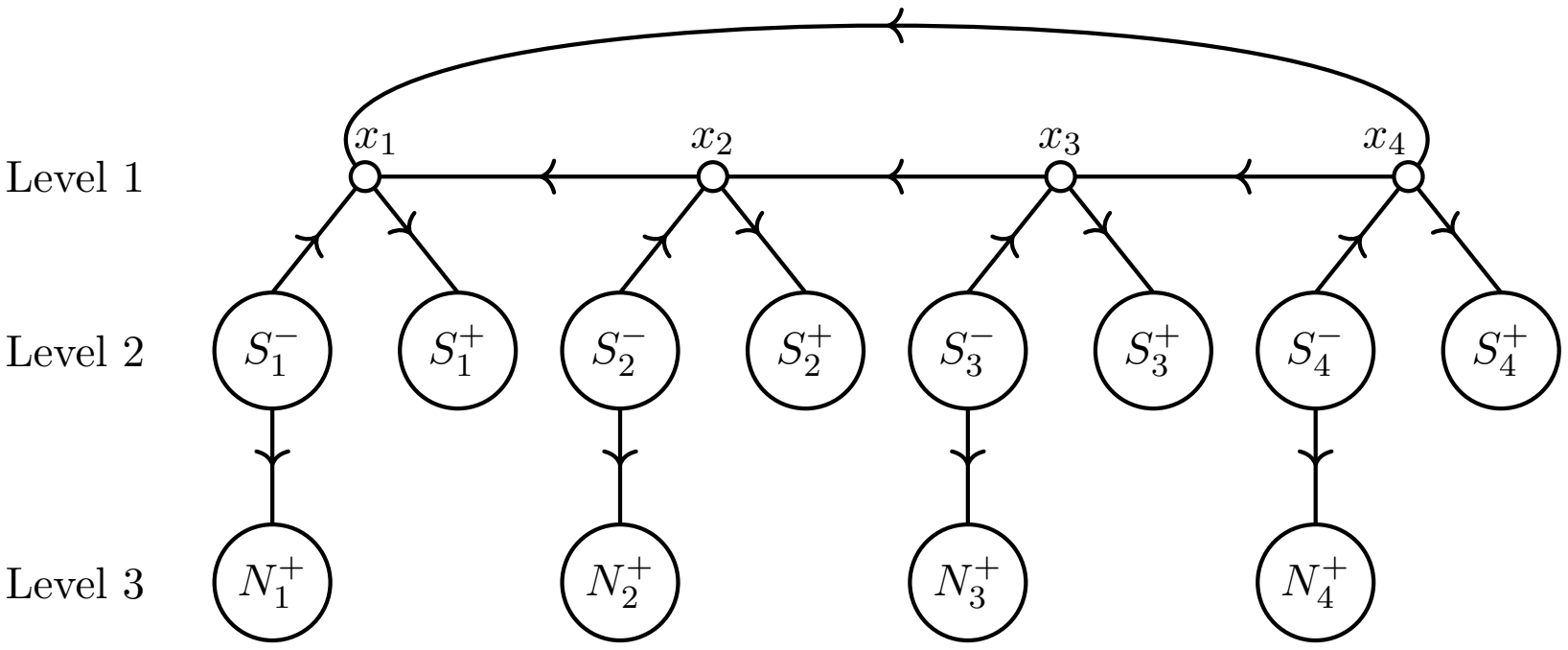
\begin{figure}[h!]
\centering
\begin{tikzpicture}[decoration={markings, mark=at position 0.5 with {\arrow{>}}}, scale=0.8, every node/.style={scale=0.8}]
\draw[thick] (5,0) edge[postaction={decorate}] (2,0) (8,0) edge[postaction={decorate}] (5,0) (11,0) edge[postaction={decorate}] (8,0) (11,0) edge[postaction={decorate}, out=45, in=135, looseness=0.7] (2,0) (1.2,-1) edge[postaction={decorate}] (2,0) (2,0) edge[postaction={decorate}] (2.8,-1) (4.2,-1) edge[postaction={decorate}] (5,0) (5,0) edge[postaction={decorate}] (5.8,-1) (7.2,-1) edge[postaction={decorate}] (8,0) (8,0) edge[postaction={decorate}] (8.8,-1) (10.2,-1) edge[postaction={decorate}] (11,0) (11,0) edge[postaction={decorate}] (11.8,-1) (1.2,-2) edge[postaction={decorate}] (1.2,-3) (4.2,-2) edge[postaction={decorate}] (4.2,-3) (7.2,-2) edge[postaction={decorate}] (7.2,-3) (10.2,-2) edge[postaction={decorate}] (10.2,-3);
\draw[thick] (1.2,-1.5) circle (0.5cm) (2.8,-1.5) circle (0.5cm) (4.2,-1.5) circle (0.5cm) (5.8,-1.5) circle (0.5cm) (7.2,-1.5) circle (0.5cm) (8.8,-1.5) circle (0.5cm) (10.2,-1.5) circle (0.5cm) (11.8,-1.5) circle (0.5cm) (1.2,-3.5) circle (0.5cm) (4.2,-3.5) circle (0.5cm) (7.2,-3.5) circle (0.5cm) (10.2,-3.5) circle (0.5cm);
\draw[thick] (2,0) node[uStyle] {} (5,0) node[uStyle] {} (8,0) node[uStyle] {} (11,0) node[uStyle] {} (1.2,-1.5) node {$S^-_1$} (2.8,-1.5) node {$S^+_1$} (4.2,-1.5) node {$S^-_2$} (5.8,-1.5) node {$S^+_2$} (7.2,-1.5) node {$S^-_3$} (8.8,-1.5) node {$S^+_3$} (10.2,-1.5) node {$S^-_4$} (11.8,-1.5) node {$S^+_4$} (1.2,-3.5) node {$N^+_1$} (4.2,-3.5) node {$N^+_2$} (7.2,-3.5) node {$N^+_3$} (10.2,-3.5) node {$N^+_4$} (2.1,0.3) node {$x_1$} (5,0.3) node {$x_2$} (8,0.3) node {$x_3$} (10.8,0.3) node {$x_4$} (-0.5,0) node {Level 1} (-0.5,-1.5) node {Level 2} (-0.5,-3.5) node {Level 3}; 
\end{tikzpicture} 
\caption{Level 1 shows the digraph $J_5$. The dipolar set $S$ in Lemma~\ref{lem-J5} is the union of the vertices in all three levels.}
\label{fig-J5}
\end{figure}

\begin{claim}
\label{claim-J5-dipolar}
$S$ is a semi-dipolar set of $D$.
\end{claim}

\begin{proof}[Proof of Claim~\ref{claim-J5-dipolar}]
Observe that $J_5$, $S^-_1$, $S^-_2$, $S^-_3$, and $S^-_4$ are 0-out-safe in $S$. We show that the remaining sets are either 1-out-safe or 1-in-safe. 

Note that $N^+_1$ is 1-out-safe in $N[J_5]$. To see this, suppose that there exists $v\in N^+_1$ with $u_1,u_2\in N^+(v)\setminus N[J_5]$. Let $w\to v$ with $w\in S^-_1$. Since $u_1,u_2\notin N(J_5)$, the edges $x_1u_1$ and $x_1u_2$ do not exist. Since $D$ is $K_3$-free, $u_1u_2$, $u_1w$, $u_2w$ and $x_1v$ do not exist. So, $D[\{x_1,w,v,u_1,u_2\}]$ forms an induced $Y^+(<>)$, a contradiction.

Similarly, $N^+_2$, $N^+_3$, and $N^+_4$ are 1-out-safe in $N[J_5]$.

Next note that $S^+_2$ is 1-out-safe in $N[J_5]$. To see this, suppose there exists $z\in S^+_2$ with $u_1,u_2\in N^+(z)\setminus N[J_5]$. Since $u_1,u_2\notin N(J_5)$, the edges $u_1x_1$ and $u_2x_1$ do not exist. Since $D$ is $K_3$-free, $u_1u_2$, $u_1x_2$, $u_2x_2$, and $x_1z$ do not exist. Now $D[\{x_1,x_2,z,u_1,u_2\}]$ forms an induced $Y^+(<>)$, a contradiction. 

Similarly, $S^+_3$ is 1-out-safe in $N[J_5]$; otherwise, we can form $Y^+(<>)$ through $x_2\from x_3$. Further, $S^+_4$ is 1-out-safe in $N[J_5]$ (through $x_3\from x_4$). 

Finally, $S^+_1$ is bad in $S$.
\end{proof}

\begin{claim}
\label{claim-J5-color}
$\dchi(D[S^-_i\cup\{x_i\}])\le1$, $\dchi_l(D[S^+_i])\le1$, and $\dchi_l(D[N^+_i])\le2$ for each $i\in[4]$.
\end{claim}

\begin{proof}[Proof of Claim~\ref{claim-J5-color}]
Since $N^+_1$ is 1-out-safe in $N[J_5]$, it does not contain a vertex $y$ with at least two out-neighbors in $N^+_1$ (otherwise, the same arguments above still work). So, $\dchi_l(D[N^+_1])\le2$, by Observation~\ref{obs-max-deg}. Similarly, $\dchi_l(D[N^+_i])\le2$ for each $i\in\{2,3,4\}$. Since $D$ is $K_3$-free, $S^-_i$ and $S^+_i$ are independent for each $i\in[4]$. So, each set is 1-dichoosable. Clearly, $x_i$ can be colored with the same color used on $S^-_i$ for each $i\in[4]$.
\end{proof}

Observe that $|S^+_1|\le1$. To see this, suppose $u_1,u_2\in S^+_1$. Recall that $u_1x_3$ and $u_2x_3$ do not exist, by the definition of $S^+_1$. Since $D$ is $K_3$-free, $u_1u_2$, $u_1x_4$, $u_2x_4$, and $x_1x_3$ do not exist. So, $D[\{x_1,x_3,x_4,u_1,u_2\}]$ forms an induced $Y^+(<>)$, a contradiction. 

Since each color is used on an in-safe or out-safe set, $\dchi_l(D[N^+_i])\le2=3-1$ and $\dchi_l(D[S^+_i])\le1=2-1$ for each $i\in[4]$, and the set of bad vertices satisfies $|S^+_1|\le 1$, we are done by Lemma~\ref{semi-dipolar-lem}.
\end{proof}

We are now ready to prove the \hyperref[y-main-lem]{Main $Y$ Lemma}. 

\begin{proof}[Proof of Main $Y$ Lemma]

By the previous three lemmas, we may assume no copy of $J_4$, $J_1$, and $J_5$ appears in $D$ whenever $\mathcal{H}=\{Y^+(>>),J_5\}$, $\mathcal{H}=\{Y^-(<>),J_5\}$, and $\mathcal{H}=\{Y^+(<>),J_4\}$, respectively. We now define the dipolar sets $S$ for the different cases of the lemma. 

\begin{definition}
\label{S-def-Y}
Define $S$ as follows (see Figure~\ref{fig-S-def-Y}):

\begin{itemize}
    \item[(a)] If $\mathcal{H}\in\{\{Y(>>)\},\{Y(<>)\}\}$, then $S=N[C]$.
    \item[(b)] If $\mathcal{H}=\{Y^-(>>),J_3\}$, then $S=C$.
    \item[(c)] If $\mathcal{H}=\{Y^+(>>),J_4,J_5\}$, then $S=C\cup I$.
    \item[(d)] If $\mathcal{H}\in\{\{Y^-(<>),J_1,J_5\}, \{Y^+(<>),J_4,J_5\}\}$, then $S=C\cup O$.
\end{itemize}    
\end{definition}

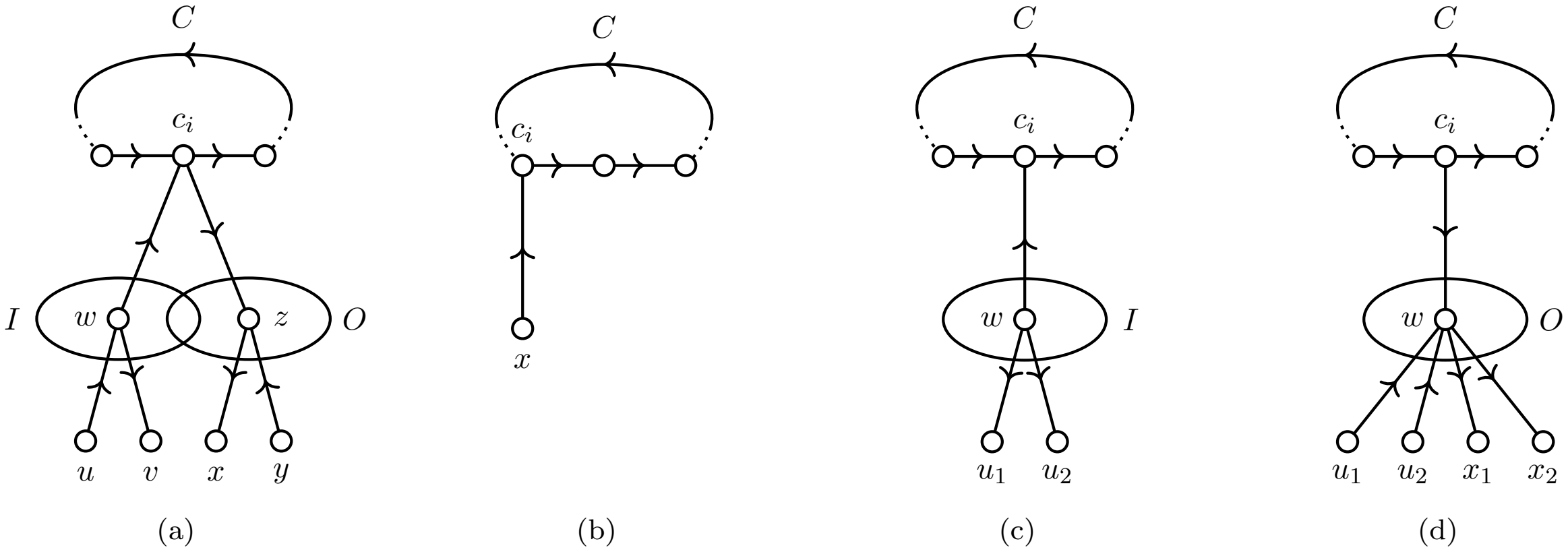
\begin{figure}[h!]
\centering
\begin{subfigure}{0.25\textwidth}
\centering
\begin{tikzpicture}[decoration={markings, mark=at position 0.5 with {\arrow{>}}}, scale=0.8, every node/.style={scale=0.8}]
\draw[thick] (0,0) edge[postaction={decorate}] (1,0) (-1,0) edge[postaction={decorate}] (0,0) (1,0) edge[dash pattern=on 1pt off 2pt on 1pt off 2pt on 1pt off 2pt on 1pt off 2pt on 80pt off 2pt on 1pt off 2pt on 1pt off 2pt on 1pt off 2pt, postaction={decorate}, out=45, in=135, looseness=3] (-1,0) (0,0) edge[postaction={decorate}] (0.8,-2) (-0.8,-2) edge[postaction={decorate}] (0, 0) (0.8,-2) edge[postaction={decorate}] (0.4,-3.5) (1.2,-3.5) edge[postaction={decorate}] (0.8,-2) (-0.8,-2) edge[postaction={decorate}] (-0.4,-3.5) (-1.2,-3.5) edge[postaction={decorate}] (-0.8,-2);
\draw[thick] (-0.8,-2) ellipse (1cm and 0.5cm) (0.8,-2) ellipse (1cm and 0.5cm) (0,0) node[uStyle] {} (-1,0) node[uStyle] {} (1,0) node[uStyle] {} (0.8,-2) node[uStyle] {} (-0.8,-2) node[uStyle] {} (-0.4,-3.5) node[uStyle] {} (0.4,-3.5) node[uStyle] {} (-1.2,-3.5) node[uStyle] {} (1.2,-3.5) node[uStyle] {} (2.1,-2) node {$O$} (-2.1,-2) node {$I$} (0,1.7) node {$C$} (0,0.4) node {$c_i$} (-1.2,-2) node {$w$} (1.2,-2) node {$z$} (-0.4,-3.9) node {$v$} (-1.2,-3.9) node {$u$} (0.4,-3.9) node {$x$} (1.2,-3.9) node {$y$};
\end{tikzpicture}
\caption{}
\end{subfigure}%
\begin{subfigure}{0.25\textwidth}
\centering
\begin{tikzpicture}[decoration={markings, mark=at position 0.5 with {\arrow{>}}}, scale=0.8, every node/.style={scale=0.8}]
\draw[thick] (-1,0) edge[postaction={decorate}] (0,0) (0,0) edge[postaction={decorate}] (1,0) (1,0) edge[dash pattern=on 1pt off 2pt on 1pt off 2pt on 1pt off 2pt on 1pt off 2pt on 80pt off 2pt on 1pt off 2pt on 1pt off 2pt on 1pt off 2pt, postaction={decorate}, out=45, in=135, looseness=3] (-1,0) (-1,-2) edge[postaction={decorate}] (-1,0);
\draw[thick] (0,0) node[uStyle] {} (-1,0) node[uStyle] {} (1,0) node[uStyle] {} (-1,-2) node[uStyle] {} (0,1.7) node {$C$} (-1,0.4) node {$c_i$} (-1,-2.4) node {$x$} (0,-3.9) node[white] {};
\end{tikzpicture}
\caption{}
\end{subfigure}%
\begin{subfigure}{0.25\textwidth}
\centering
\begin{tikzpicture}[decoration={markings, mark=at position 0.5 with {\arrow{>}}}, scale=0.8, every node/.style={scale=0.8}]
\draw[thick] (0,0) edge[postaction={decorate}] (1,0) (-1,0) edge[postaction={decorate}] (0,0) (1,0) edge[dash pattern=on 1pt off 2pt on 1pt off 2pt on 1pt off 2pt on 1pt off 2pt on 80pt off 2pt on 1pt off 2pt on 1pt off 2pt on 1pt off 2pt, postaction={decorate}, out=45, in=135, looseness=3] (-1,0) (0,-2) edge[postaction={decorate}] (0,0) (0,-2) edge[postaction={decorate}] (-0.4,-3.5) (0,-2) edge[postaction={decorate}] (0.4,-3.5);
\draw[thick] (0,-2) ellipse (1cm and 0.5cm) (0,0) node[uStyle] {} (-1,0) node[uStyle] {} (1,0) node[uStyle] {} (1.3,-2) node {$I$} (0,1.7) node {$C$} (0,0.4) node {$c_i$} (0,-2) node[uStyle] {} (-0.4,-2) node {$w$} (-0.4,-3.5) node[uStyle] {} (-0.4,-3.9) node {$u_1$} (0.4,-3.5) node[uStyle] {} (0.4,-3.9) node {$u_2$};
\end{tikzpicture}
\caption{}
\end{subfigure}%
\begin{subfigure}{0.25\textwidth}
\centering
\begin{tikzpicture}[decoration={markings, mark=at position 0.5 with {\arrow{>}}}, scale=0.8, every node/.style={scale=0.8}]
\draw[thick] (0,0) edge[postaction={decorate}] (1,0) (-1,0) edge[postaction={decorate}] (0,0) (1,0) edge[dash pattern=on 1pt off 2pt on 1pt off 2pt on 1pt off 2pt on 1pt off 2pt on 80pt off 2pt on 1pt off 2pt on 1pt off 2pt on 1pt off 2pt, postaction={decorate}, out=45, in=135, looseness=3] (-1,0) (0,0) edge[postaction={decorate}] (0,-2) (-1.2,-3.5) edge[postaction={decorate}] (0,-2) (-0.4,-3.5) edge[postaction={decorate}] (0,-2) (0,-2) edge[postaction={decorate}] (0.4,-3.5) (0,-2) edge[postaction={decorate}] (1.2,-3.5);
\draw[thick] (0,-2) ellipse (1cm and 0.5cm) (0,0) node[uStyle] {} (-1,0) node[uStyle] {} (1,0) node[uStyle] {} (1.3,-2) node {$O$} (0,1.7) node {$C$} (0,0.4) node {$c_i$} (0,-2) node[uStyle] {} (-0.4,-2) node {$w$} (-1.2,-3.5) node[uStyle] {} (-1.2,-3.9) node {$u_1$} (-0.4,-3.5) node[uStyle] {} (-0.4,-3.9) node {$u_2$} (0.4,-3.5) node[uStyle] {} (0.4,-3.9) node {$x_1$} (1.2,-3.5) node[uStyle] {} (1.2,-3.9) node {$x_2$};
\end{tikzpicture}
\caption{}
\end{subfigure}
\caption{The dipolarity argument of Cases (a-d) in Claim~\ref{S-claim-Y-dipolar}.}
\label{fig-S-def-Y}
\end{figure}

\begin{claim}
\label{S-claim-Y-dipolar}
In Definition~\ref{S-def-Y}, it holds that $S$ is a dipolar set for Cases (a) and (b), and $S$ is a semi-dipolar set for Cases (c) and (d).  
\end{claim}

\begin{proof}[Proof of Claim~\ref{S-claim-Y-dipolar}]

\textbf{Case (a)}. Note that $C$ is 0-in-safe in $S$. Moreover, $I$ is 0-out-safe in $N[C]$ when $\mathcal{H}=\{Y(<>)\}$, while every vertex in $I\setminus IO$ is either 0-in-safe or 0-out-safe in $N[C]$ when $\mathcal{H}=\{Y(>>)\}$, i.e., $I\setminus IO$ can be partitioned into two sets $I^+$ and $I^-$, where $I^+$ is 0-out-safe in $N[C]$ and $I^-$ is 0-in-safe in $N[C]$. To see this, suppose there exists $w\in I$ such that $u\in N^-(w)\setminus N[C]$ and $v\in N^+(w)\setminus N[C]$. Let $w\to c_i$ with $c_i\in C$ for some $i\in \mathbb{N}$; see Figure~\ref{fig-S-def-Y}(a). Note that $uc_{i+1}$, $vc_{i+1}$, and $vc_{i-1}$ do not exist since $u,v\not\in N[C]$. Since $D$ is $K_3$-free, $uv$, $uc_i$, $vc_i$, $wc_{i+1}$, $c_{i-1}c_{i+1}$, and $wc_{i-1}$ do not exist. Now $D[\{u,v,w,c_i,c_{i+1}\}]$ and $D[\{c_i,c_{i-1},c_{i+1},w,v\}]$ form an induced $Y(>>)$ and $Y(<>)$, respectively, a contradiction. 

Similarly, $O$ is 0-out-safe in $N[C]$ when $\mathcal{H}=\{Y(>>)\}$, while every vertex in $O\setminus IO$ is either 0-in-safe or 0-out-safe in $N[C]$ when $\mathcal{H}=\{Y(<>)\}$, i.e., $O\setminus IO$ can be partitioned into two sets $O^+$ and $O^-$, where $O^+$ is 0-out-safe in $N[C]$ and $O^-$ is 0-in-safe in $N[C]$. To see this, suppose there exists $z\in O$ such that $x\in N^+(z)\setminus N[C]$ and $y\in N^-(z)\setminus N[C]$. Let $z\from c_i$ with $c_i\in C$ for some $i\in \mathbb{N}$; see Figure~\ref{fig-S-def-Y}(a). Note that $xc_{i+1}$, $yc_{i+1}$, and $xc_{i-1}$ do not exist since $x,y\not\in N[C]$. Since $D$ is $K_3$-free, $xy$, $xc_i$, $yc_i$, $zc_{i+1}$, $c_{i-1}c_{i+1}$, and $zc_{i-1}$ do not exist. Now $D[\{x,y,z,c_i,c_{i+1}\}]$ and $D[\{c_i,c_{i-1},c_{i+1},z,x\}]$ form an induced $Y(<>)$ and $Y(>>)$, respectively, a contradiction. Thus, $S$ is a dipolar set of $D$.

\textbf{Case (b).} Note that $C$ is 0-in-safe in $S$. To see this, suppose there exists $x\in N^-(C)\setminus C$. Consider the out-neighbors of $x$ on $C$. Since $C$ has odd length, there exists an out-neighbor of $x$ $c_i\in C$ for some $i\in\mathbb{N}$ such that $x\not\to c_{i+2}$, by pigeonhole; see Figure~\ref{fig-S-def-Y}(b). Observe that $c_{i+2}\not\to x$ and $c_{i+2}\not\to c_{i-1}$; otherwise $c_{i+2}\to x\to c_i\to c_{i+1}\to c_{i+2}$ and $c_{i+2}\to c_{i-1}\to c_i\to c_{i+1}\to c_{i+2}$, respectively, form $J_3$. Moreover, $c_{i-1}\not\to c_{i+2}$; otherwise, $c_{i-1}\to c_{i+2}\tos c_{i-1}$ is a shorter odd cycle than $C$, a contradiction. Since $D$ is $K_3$-free, $xc_{i-1}$, $xc_{i+1}$, $c_{i-1}c_{i+1}$, and $c_ic_{i+2}$ do not exist. Now $D[\{x,c_{i-1},c_i,c_{i+1},c_{i+2}\}]$ forms an induced $Y^-(>>)$, a contradiction. Thus, $S$ is a dipolar set of $D$.

\textbf{Case (c).} Note that $C$ is 0-in-safe in $S$. Moreover, $I$ is 1-out-safe in $C$. To see this, suppose there exists $w\in I$ such that $u_1,u_2\in N^+(w)\setminus C$. Let $w\to c_i$ with $c_i\in C$ for some $i\in \mathbb{N}$; see Figure~\ref{fig-S-def-Y}(c). Note that $u_1\not\to c_{i+1}$ and $u_2\not\to c_{i+1}$; otherwise, $u_1\to c_{i+1}\from c_i\from w\to u_1$ and $u_2\to c_{i+1}\from c_i\from w\to u_2$, respectively, form $J_4$. Moreover, $c_{i+1}\not\to u_1$ and $c_{i+1}\not\to u_2$; otherwise, $c_{i+1}\to u_1\from w\to c_i\to c_{i+1}$ and $c_{i+1}\to u_2\from w\to c_i\to c_{i+1}$, respectively, form $J_5$. Since $D$ is $K_3$-free, $u_1u_2$, $u_1c_i$, $u_2c_i$, and $wc_{i+1}$ do not exist. Now $D[\{u_1,u_2,w,c_i,c_{i+1}\}]$ forms an induced $Y^+(>>)$, a contradiction. Thus, $S$ is a semi-dipolar set of $D$.

\textbf{Case (d).} Note that $C$ is 0-out-safe in $S$. Moreover, $O$ is 1-in-safe in $C$ when $\mathcal{H}=\{Y^-(<>),J_1,J_5\}$ and 1-out-safe in $C$ when $\mathcal{H}=\{Y^+(<>),J_4,J_5\}$. To see this, first suppose $\mathcal{H}=\{Y^-(<>),J_1,J_5\}$ and there exists $w\in O$ such that $u_1,u_2\in N^-(w)\setminus C$. Let $w\from c_i$ with $c_i\in C$ for some $i\in \mathbb{N}$; see Figure~\ref{fig-S-def-Y}(d). Note that $u_1\not\to c_{i+1}$ and $u_2\not\to c_{i+1}$; otherwise, $u_1\to c_{i+1}\from c_i\to w\from u_1$ and $u_2\to c_{i+1}\from c_i\to w\from u_2$, respectively, form $J_1$. Moreover, $c_{i+1}\not\to u_1$ and $c_{i+1}\not\to u_2$; otherwise, $c_{i+1}\to u_1\to w\from c_i\to c_{i+1}$ and $c_{i+1}\to u_2\to w\from c_i\to c_{i+1}$, respectively, form $J_5$. Since $D$ is $K_3$-free, $u_1u_2$, $u_1c_i$, $u_2c_i$, and $wc_{i+1}$ do not exist. Now $D[\{u_1,u_2,w,c_i,c_{i+1}\}]$ forms an induced $Y^-(<>)$, a contradiction.

A similar argument works when $\mathcal{H}=\{Y^+(<>),J_4,J_5\}$ and there exists $w\in O$ such that $x_1,x_2\in N^+(w)\setminus C$; see Figure~\ref{fig-S-def-Y}(d). Thus, $S$ is a semi-dipolar set of $D$.
\end{proof}

\begin{claim}
\label{S-claim-Y-color}
In Definition~\ref{S-def-Y}, we have $\dchi(D[C])\le3$ for all cases. Moreover, $\dchi(D[S])\le 21$ and $\dchi(D[S])\le3$ for Cases (a) and (b), respectively. Further, $\dchi_l(D[I])\le 2$ for Case (c) and $\dchi_l(D[O])\le 2$ for Case (d).
\end{claim}
 
\begin{proof}[Proof of Claim~\ref{S-claim-Y-color}]

Recall that $C$ is a shortest odd directed cycle of $D$, so $\dchi(D[C\setminus\{c_1\}])\le2$, by Lemma~\ref{odd-cycle-lem}. Thus, $\dchi(D[C])\le3$ for every case; in particular, $\dchi(D[S])\le3$ for Case (b).

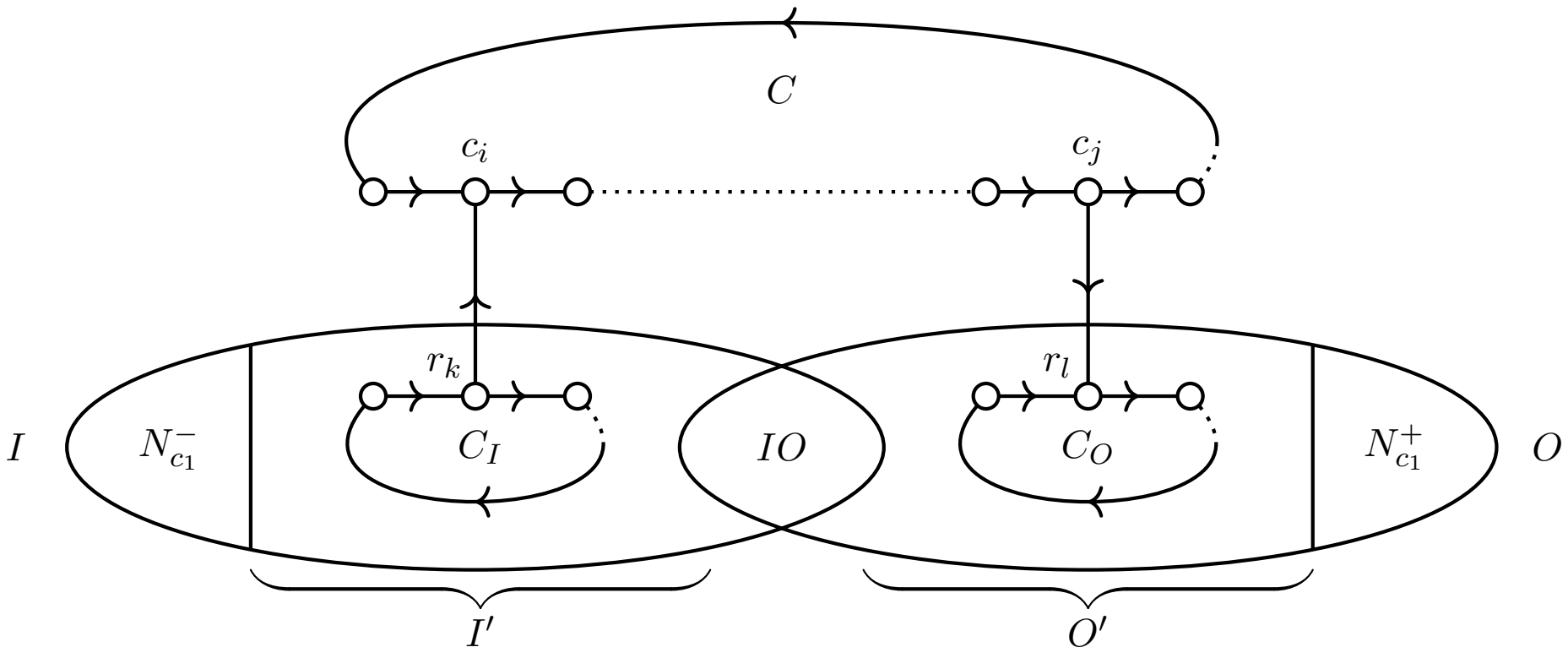
\begin{figure}[h!]
\centering
\begin{tikzpicture}[decoration={markings, mark=at position 0.5 with {\arrow{>}}}, scale=0.8, every node/.style={scale=0.8}]
\draw[thick] (0.5,0) edge[postaction={decorate}] (1.5,0) (1.5,0) edge[postaction={decorate}] (2.5,0) (2.5,0) edge[dotted] (6.5,0) (6.5,0) edge[postaction={decorate}] (7.5,0) (7.5,0) edge[postaction={decorate}] (8.5,0) (8.5,0) edge[dash pattern=on 1pt off 2pt on 1pt off 2pt on 1pt off 2pt on 1pt off 2pt on 240pt off 2pt on 1pt off 2pt on 1pt off 2pt on 1pt off 2pt, postaction={decorate}, out=45, in=135] (0.5,0) (0.5,-2) edge[postaction={decorate}] (1.5,-2) (1.5,-2) edge[postaction={decorate}] (2.5,-2) (2.5,-2) edge[dash pattern=on 1pt off 2pt on 1pt off 2pt on 1pt off 2pt on 1pt off 2pt on 85pt off 2pt on 1pt off 2pt on 1pt off 2pt on 1pt off 2pt, postaction={decorate}, out=-45, in=-135, looseness=2.5] (0.5,-2) (6.5,-2) edge[postaction={decorate}] (7.5,-2) (7.5,-2) edge[postaction={decorate}] (8.5,-2) (8.5,-2) edge[dash pattern=on 1pt off 2pt on 1pt off 2pt on 1pt off 2pt on 1pt off 2pt on 85pt off 2pt on 1pt off 2pt on 1pt off 2pt on 1pt off 2pt, postaction={decorate}, out=-45, in=-135, looseness=2.5] (6.5,-2) (1.5,-2) edge[postaction={decorate}] (1.5,0) (7.5,0) edge[postaction={decorate}] (7.5,-2);
\draw[thick] (1.5,-2.5) ellipse (4cm and 1.2cm) (7.5,-2.5) ellipse (4cm and 1.2cm) (-0.7,-1.5) -- (-0.7,-3.5) (9.7,-1.5) -- (9.7,-3.5) (4.5,-2.5) node {$IO$} (-1.5,-2.5) node {$N^-_{c_1}$} (10.5,-2.5) node {$N^+_{c_1}$} (-3,-2.5) node {$I$} (12,-2.5) node {$O$} (1.55,-4.3) node {$I'$} (7.5,-4.3) node {$O'$} (4.5,1) node {$C$} (1.55,-2.5) node {$C_I$} (7.5,-2.5) node {$C_O$} (1.5,0.4) node {$c_i$} (7.5,0.4) node {$c_j$} (1.2,-1.7) node {$r_k$} (7.2,-1.7) node {$r_l$};
\draw[thick, decorate, decoration={calligraphic brace, mirror, amplitude=3mm}] (-0.7,-3.7) -- (3.8,-3.7);
\draw[thick, decorate, decoration={calligraphic brace, mirror, amplitude=3mm}] (5.3,-3.7) -- (9.7,-3.7);
\foreach \i in {0.5,1.5,2.5,6.5,7.5,8.5}
\draw[thick] (\i,0) node[uStyle] {} (\i,-2) node[uStyle] {};
\end{tikzpicture}
\caption{The dicoloring argument for Case (a) in Claim~\ref{S-claim-Y-color}.}
\label{fig-S-def-Y-color}
\end{figure}

For Case (a), let $N^-_{c_1}=N^-_I(c_1)\setminus IO$ and $I'=I\setminus (IO\cup N^-_{c_1})$. Define $N^+_{c_1}$ and $O'$ analogously.  Recall that $IO\subseteq I$ and $IO\subseteq O$, so $IO$ is 0-out-safe in $S$, by Case (a) in the proof of Claim~\ref{S-claim-Y-dipolar}. Further, $\dchi(D[IO])\le12$, by Lemma~\ref{IO-color}. Since $D$ is $K_3$-free, $N(c_1)$ is independent. In addition, every vertex in $I\cup O$ is either 0-in-safe or 0-out-safe in $S$, by Case (a) in the proof of Claim~\ref{S-claim-Y-dipolar}. So, $N(c_1)$ can be partitioned into a 0-in-safe set and a 0-out-safe set, each of which is 1-dicolorable. Equivalently, $\dchi(D[N^-_{c_1}\cup N^+_{c_1}])\le2$. Now we dicolor $I'$ and $O'$.

For every $v\in O'$ (resp. $v\in I'$), denote by $f(v)$ the smallest index such that $c_{f(v)}$ is an in-neighbor (resp. out-neighbor) of $v$ on $C$. For each $x\in[2]$, let $S^x_O=\{v\in O': f(v)\equiv x \text{ mod } 2\}$ and let $S^x_I=\{v\in I': f(v)\equiv x \text{ mod } 2\}$.

\textbf{Case (a).} First we handle the case when $\mathcal{H}=\{Y(>>)\}$. Observe that $I'$ contains no directed cycle $C_I$. To see this, suppose $C_I$ exists with vertices $r_1,r_2,\dots,r_q$ in cyclic order. Let $i$ be the largest index such that $c_i$ has a neighbor, say $r_k$, on $C_I$; see Figure~\ref{fig-S-def-Y-color}. Observe that $c_{i+1}r_{k-1}$ and $c_{i+1}r_{k+1}$ do not exist, by the choice of $i$ (recall that $I'$ contains no neighbors of $c_1$, so $c_{i+1}=c_1$ at worst). Since $D$ is $K_3$-free, $r_{k+1}r_{k-1}$, $r_{k-1}c_i$, $r_{k+1}c_i$, and $c_{i+1}r_k$ do not exist. Now $D[\{r_{k-1},r_k,r_{k+1},c_i,c_{i+1}\}]$ forms an induced $Y(>>)$, a contradiction. Recall that $I'$ can be partitioned into a 0-out-safe set and a 0-in-safe set, by Case (a) in the proof of Claim~\ref{S-claim-Y-dipolar}. Thus, $\dchi(D[I'])\le1+1=2$.

Observe that $O'=S^1_O\cup S^2_O$. Note that $S^x_O$ contains no directed cycle $C_O$ for each $x\in[2]$. To see this, fix $x\in[2]$, and suppose $C_O$ exists with vertices $r_1,r_2,\dots,r_q$ in cyclic order. Let $j$ be the smallest index such that $c_j$ has a neighbor, say $r_l$, on $C_O$; see Figure~\ref{fig-S-def-Y-color}. Observe that $r_{l+1}c_{j-1}$ does not exist and $f(r_{l+1})>j-1$ and $f(r_l)>j-1$, by the choice of $j$. This implies $f(r_l)=j$. Since $D$ is $K_3$-free, $f(r_{l+1})\neq j$. Furthermore, $f(r_{l+1})\neq j+1$ since $j=f(r_l)\equiv f(r_{l+1})\equiv x\bmod 2$ but $j+1\not\equiv j\bmod 2$ (If $j+1=1$, then $c_{j+1}r_{l+1}$ does not exist, by the definition of $O'$). Since $D$ is $K_3$-free, $c_{j-1}c_{j+1}$, $c_{j-1}r_l$, $c_{j+1}r_l$, and $c_jr_{l+1}$ do not exist. Now $D[\{r_l,r_{l+1},c_{j-1},c_j,c_{j+1}\}]$ forms $Y(>>)$, a contradiction. Thus, $\dchi(D[O'])\le1+1=2$. 

Now $\dchi(D[S])\le \dchi(D[C])+\dchi(D[N^-_{c_1}\cup N^+_{c_1}])+\dchi(D[IO])+\dchi(D[I'])+\dchi(D[O'])\le 3+2+12+2+2=21$.

Next we handle the case when $\mathcal{H}=\{Y(<>)\}$. Observe that $O'$ contains no directed cycle $C_O$. To see this, suppose $C_O$ exists with vertices $r_1,r_2,\dots,r_q$ in cyclic order. Let $j$ be the largest index such that $c_j$ has a neighbor, say $r_l$, on $C_O$; see Figure~\ref{fig-S-def-Y-color}. Observe that $c_{j+1}r_{l-1}$ and $c_{j+1}r_{l+1}$ do not exist, by the choice of $j$. Since $D$ is $K_3$-free, $r_{l+1}r_{l-1}$, $r_{l-1}c_j$, $r_{l+1}c_j$, and $c_{j+1}r_l$ do not exist. Now $D[\{r_{l-1},r_l,r_{l+1},c_j,c_{j+1}\}]$ forms an induced $Y(<>)$, a contradiction. Recall that $O'$ can be partitioned into a 0-out-safe set and a 0-in-safe set, by Case (a) in the proof of Claim~\ref{S-claim-Y-dipolar}. Thus, $\dchi(D[O'])\le1+1=2$.

Observe that $I'=S^1_I\cup S^2_I$. Note that $S^x_I$ contains no directed cycle $C_I$ for each $x\in[2]$. To see this, fix $x\in[2]$, and suppose $C_I$ exists with vertices $r_1,r_2,\dots,r_q$ in cyclic order. Let $i$ be the smallest index such that $c_i$ has a neighbor, say $r_k$, on $C_I$; see Figure~\ref{fig-S-def-Y-color}. Observe that $r_{k+1}c_{i-1}$ does not exist and $f(r_{k+1})>i-1$ and $f(r_k)>i-1$, by the choice of $i$. This implies $f(r_k)=i$. Since $D$ is $K_3$-free, $f(r_{k+1})\neq i$. Furthermore, $f(r_{k+1})\neq i+1$ since $i=f(r_k)\equiv f(r_{k+1})\equiv x\bmod 2$ but $i+1\not\equiv i\bmod 2$. Since $D$ is $K_3$-free, $c_{i-1}c_{i+1}$, $c_{i-1}r_k$, $c_{i+1}r_k$, and $c_ir_{k+1}$ do not exist. Now $D[\{r_k,r_{k+1},c_{i-1},c_i,c_{i+1}\}]$ forms $Y(<>)$, a contradiction. Thus, $\dchi(D[I'])\le1+1=2$. 

Now $\dchi(D[S])\le \dchi(D[C])+\dchi(D[N^-_{c_1}\cup N^+_{c_1}])+\dchi(D[IO])+\dchi(D[I'])+\dchi(D[O'])\le 3+2+12+2+2=21$.

\textbf{Case (c).} By Case (c) in the proof of Claim~\ref{S-claim-Y-dipolar}, we know $I$ is 1-out-safe in $C$. So, $I$ does not contain a vertex $y$ with at least two out-neighbors in $I$. Thus, $\dchi_l(D[I])\le2$, by Observation~\ref{obs-max-deg}.

\textbf{Case (d).} By Case (d) in the proof of Claim~\ref{S-claim-Y-dipolar}, we know $O$ is 1-in-safe (resp. 1-out-safe) in $C$ when $\mathcal{H}=\{Y^-(<>),J_1,J_5\}$ (resp. $\mathcal{H}=\{Y^+(<>),J_4,J_5\}$). So, $O$ does not contain a vertex $y$ with at least two in-neighbors (resp. out-neighbors) in $O$. Thus, $\dchi_l(D[O])\le2$, by Observation~\ref{obs-max-deg}.
\end{proof}

For Cases (a) and (b), since each color is used on a 0-in-safe or a 0-out-safe set, we are done by Lemma~\ref{dipolar-lem}.

For Cases (c) and (d), since each color is used on an in-safe or out-safe set, $\dchi_l(D[I])\le2=3-1$,  $\dchi_l(D[O])\le2=3-1$, and $\dchi(D[C])\le3$, we are done by Lemma~\ref{semi-dipolar-lem}.
\end{proof}

\bibliographystyle{plainurl}
\footnotesize{
\bibliography{references}
}	

\end{document}